\PassOptionsToPackage{dvipsnames}{xcolor}
\documentclass[review,leqno]{siamart250211}

\usepackage[utf8]{inputenc}

\usepackage{esint}
\usepackage{amsmath}
\usepackage{amssymb}
\usepackage{bm}
\usepackage{bbm}
\usepackage{booktabs}
\usepackage{graphicx}
\usepackage{listings}
\usepackage[numbers,sort&compress]{natbib}
\usepackage{pgfplots}
\usepackage{pgfplotstable}
\usepackage{subcaption}
\usepackage{tikz}

\usepackage{mydef}
\usepackage[normalem]{ulem}

\definecolor{C0}{HTML}{1F77B4}\definecolor{C1}{HTML}{FF7F0E}
\definecolor{C2}{HTML}{2CA02C}
\tikzset{
  imex11/.style={C0, semithick}, gsaimex22/.style={C1, semithick},
  imex33/.style={C2, semithick},
  dg/.style={solid},
  reference/.style={black, semithick}}
\pgfplotsset{
  sec5 legend/.style={hide axis, width=2cm, height=2cm, xmin=0, xmax=1,
    ymin=0, ymax=1, legend columns=4, legend cell align=left,
    legend style={at={(0.5,0.5)}, anchor=center, draw=none, font=\scriptsize,
      /tikz/every even column/.append style={column sep=.5em}},
    legend image code/.code={\draw[##1] (0cm,0cm) -- (0.5cm,0cm);}},
}
\newcommand{\schemelegend}[1]{%
  \begin{tikzpicture}
    \begin{axis}[sec5 legend]
      \addlegendimage{imex11}\addlegendentry{IMEX(1,1)}
      \addlegendimage{imex33}\addlegendentry{IMEX(3,3)}
      \addlegendimage{gsaimex22}\addlegendentry{GSA-IMEX(2,2)}
      #1
    \end{axis}
  \end{tikzpicture}}
\newcommand{\referencelegend}{%
  \addlegendimage{reference}\addlegendentry{fully explicit reference}}
\newcommand{\schemecurve}[4]{%
  \IfFileExists{#1_#2_#3.txt}{\addplot[#2, #3] table[#4] {#1_#2_#3.txt};}{}}
\newcommand{\schemecurves}[2]{%
  \schemecurve{#1}{imex11}{dg}{#2}%
  \schemecurve{#1}{imex33}{dg}{#2}%
  \schemecurve{#1}{gsaimex22}{dg}{#2}}

\pgfplotsset{colormap={rdbu}{rgb255=(5,48,97) rgb255=(33,102,172)
  rgb255=(67,147,195) rgb255=(146,197,222) rgb255=(209,229,240)
  rgb255=(247,247,247) rgb255=(253,219,199) rgb255=(244,165,130)
  rgb255=(214,96,77) rgb255=(178,24,43) rgb255=(103,0,31)}}
\newlength{\snapshotwidth}
\newcommand{\snapshotbox}[6]{%
  \begin{tikzpicture}[baseline=(current axis.south)]
    \begin{axis}[
      scale only axis, width=\snapshotwidth, #5, axis on top,
      tick label style={font=\scriptsize},
      title={#2}, title style={font=\small, yshift=-1ex},
      point meta min=#3, point meta max=#4,
      colorbar style={width=.2cm, tick label style={font=\scriptsize}},
      #6]
      \IfFileExists{#1}{\addplot graphics[#5] {#1};}{}
    \end{axis}
  \end{tikzpicture}}
\newcommand{\snapshot}[4]{%
  \snapshotbox{#1}{#2}{-#3}{#3}{xmin=-1, xmax=1, ymin=-.5, ymax=.5}{%
    height=.5\snapshotwidth, xtick={-1,-.5,0,.5,1}, ytick={-.5,0,.5},
    colormap name=rdbu, #4}}

\let\cite=\citet

\begin{document}

\newcommand{\TheTitle}{%
  An asymptotic preserving IMEX finite element method for the barotropic
  Euler equations at all Mach numbers} \newcommand{\TheAuthors}{D. C.
  Pecoraro, J-L. Guermond, M. Maier}

\renewcommand{\thefootnote}{\arabic{footnote}}

\title{{\TheTitle}%
  \thanks{Draft version, \today%
  \funding{This material is based upon work supported in part by the
  National Science Foundation grants DMS-2045636 (DP, MM), DMS-2110868
  (JLG), by the Air Force Office of Scientific Research, USAF, under
  grant/contract number FA9550-23-1-0007 (DP, JLG, MM), the Army Research
  Office, under grant number W911NF-19-1-0431 (JLG), and the U.S.
  Department of Energy by Lawrence Livermore National Laboratory under
  Contracts B640889, B641173 (JLG).}}}

\author{David C. Pecoraro\footnotemark[2] \and Jean-Luc
Guermond\footnotemark[2] \and Matthias~Maier\footnotemark[2]}

\maketitle

\renewcommand{\thefootnote}{\fnsymbol{footnote}}

\footnotetext[2]{%
  Department of Mathematics, Texas A\&M University, 3368 TAMU, College
  Station, TX 77843, USA.}

\renewcommand{\thefootnote}{\arabic{footnote}}

\begin{abstract}
  An asymptotic preserving finite element method for the barotropic
  compressible Euler equations at all Mach numbers is developed. The method
  is a predictor-corrector scheme embedded into IMEX Runge--Kutta schemes.
  The explicit predictor is an invariant domain preserving convex limiting
  scheme that solves the Euler equations with a restricted pressure of
  bounded sound speed. The implicit corrector treats the acoustic part by
  solving a linear elliptic problem for a pressure potential. Density and
  momentum are approximated with discontinuous and the potential with
  continuous $\mathbb{Q}^1$ finite elements. The method is high-order
  accurate in time, its CFL condition is determined by the wave speeds of
  the restricted system, which are bounded uniformly in the Mach number,
  and in the zero Mach number limit it reduces to a pressure correction
  method for the incompressible Euler equations. The method is tested on
  an isentropic vortex, two Riemann problems, and an acoustic pulse
  crossing a Gresho vortex.
\end{abstract}

\begin{keywords}
  Asymptotic preserving, high order, structure preserving, IMEX, finite
  element, compressible Euler, all Mach Euler, pressure correction
\end{keywords}

\begin{AMS}
  65M60, 65M12, 35L65, 35Q31, 76M10, 76N15
\end{AMS}

\pagestyle{myheadings} \thispagestyle{plain}
\markboth{\TheAuthors}{AP IMEX FEM for All-Mach Barotropic Euler}


\section{Introduction}
This paper is concerned with the numerical approximation of the barotropic
compressible Euler equations at all Mach numbers. Our main objective is to
create a numerical solver that is provably robust in both the compressible
(order unity Mach number) and incompressible regimes (Mach numbers near
zero). The creation of such a solver is important in the simulation of
flows where both highly compressible and essentially incompressible regimes
are present. Such solvers have been of particular interest in the
astrophysics community where type Ia
supernovae involve such flows \citep{Almgren_2007,
Wunsch_2004, Hillebrandt_2000}.
\subsection{Compressible Euler equations and the low Mach limit}
Barotropic compressible fluid flow can be modeled by the compressible Euler
equations: Let $\Omega$ be an open subset of $\mathbb{R}^d$ with $d =
1,2,3$ and let $T > 0$ be the final time. We seek a density $\rho$ and
momentum field $\bbm = (m_1, \ldots, m_d)$ such that the following
equations
\begin{align}
  \begin{cases}
    \begin{aligned}
      \partial_t\rho \;+\; \nabla\cdot\bbm
      &\;=\; 0,
      \\[0.5em]
      \partial_t \bbm \;+\; \nabla\cdot\Big(\frac{1}{\rho}\bbm\otimes\bbm\Big)
      + \nabla p
      &\;=\; 0,
    \end{aligned}
  \end{cases}
  \label{eq:compressible_Euler}
\end{align}
hold for all $(\bx, t) \in \Omega\times (0, T)$. In
order to close the system, the pressure $p$ is related to thermodynamic
variables through a barotropic equation of state $p = p(\rho)$. After
introducing non-dimensional variables and performing a rescaling, this set
of equations can be written in non-dimensional form as
\begin{align}
	\label{eq:nondimensional_euler}
  \begin{cases}
    \begin{aligned}
      \partial_t\rho \;+\; \nabla\cdot\bbm
      &\;=\; 0,
      \\[0.5em]
      \partial_t \bbm \;+\; \nabla\cdot\Big(\frac{1}{\rho}\bbm\otimes\bbm\Big)
      + \frac{1}{\varepsilon^2}\nabla p
      &\;=\; 0,
    \end{aligned}
  \end{cases}
\end{align}
where we abuse notation and use $\rho, \bbm, p$ for the non-dimensional
variables as well. The quantity $\varepsilon > 0$ is often referred to as
the \textit{global Mach number} and is given by the ratio of the mean
velocity and mean sound speed. This rescaling reveals a singularly
perturbed system in $\varepsilon$ whose limit $\varepsilon\to 0$ has been a
topic of study for decades\citep{Schochet_theory_of_low_mach_flows,
Thomas_Alazard_mini_course_low_mach}. This singular limit is commonly
referred to as the \textit{low Mach limit} of the compressible Euler
equations.

In the 80s, Klainerman and Majda studied the low Mach limit in the context
of isentropic compressible fluids
\citep{Klainerman_Majda_singular_limits,
Klainerman_Majda_compressible_fluids} and gave rigorous justification that
in the limit $\varepsilon\to 0$, one recovers the incompressible Euler
equations. See also \citep{Ukai_incompressible_limit,
asano_incompressible_1987, Schochet_incompressible_limit,
Metivier_Schochet_incompressible_limit}, among others,
and \citep{klein_semi-implicit_1995, meister_asymptotic_1999,
mueller_low-mach-number_1998} for formal asymptotic analyses. For
solutions to the barotropic compressible Euler equations, the velocity $\bv
= \bbm/\rho$ is the sum of an incompressible flow and fast, highly
oscillatory acoustic waves,
\citep{Klainerman_Majda_compressible_fluids}. It is these fast acoustic
waves that make the rigorous justification of the low Mach limit in bounded
domains difficult \citep{Thomas_Alazard_mini_course_low_mach} and the
numerical simulation of low Mach number flows challenging.

\subsection{Compressible and Incompressible Solvers}
In many areas of physics, such as the evolution of stars in astrophysics,
flows that exhibit both highly subsonic regions, characterized by low Mach
numbers, and supersonic regions are common \citep{Almgren_2007}. Due to the
presence of low Mach number regions, the convective dynamics of the fluid
occur at time scales much larger than that of the acoustics. For small
enough Mach numbers, the acoustics are negligible and the flow can be
treated as incompressible. The simulation of incompressible flows is often
performed using pressure correction methods. These methods were first
developed by Chorin and Temam \citep{Chorin, Temam1968}
and have since been subject to comprehensive research
\citep{Guermond_Projection_Approx, ApproxProjection,
KARNIADAKIS1991414, GUERMOND_INCOMPRESSIBLE, FEHN2017392,
Guermond_Projection_Error}. However, when compression effects must also be
taken into account, this incompressible assumption no longer holds and a
standard pressure correction method is not applicable. On the other hand,
resolving the fast acoustics at low Mach numbers can lead to severe
degradation in time step size for explicit solvers and
loss of accuracy for artificial viscosity based methods
\citep{guillard_behaviour_1999, GUILLARD2004655,
dellacherie_analysis_2010}. While implicit solvers can be used, provable
robustness can be challenging and they are often computationally expensive
due to large nonlinear solves. As a result, there has been extensive
research into the development of numerical solvers that are able to
accurately represent flows where both regimes are
present~\citep{klein_semi-implicit_1995, degond_all_2011,
haack_all-speed_2012, Cordier_2012, Miczek2015, dimarco_study_2017,
herbin_low_2018, goudon_asymptotic_2020, bonner_compressible_nodate,
boscarino_all_2018, boscarino_high_2019}, among others. Recently,
\citep{anandan_provably_2025} provides provable robustness including
entropy stability. There is a large body of literature regarding finite
volume discretizations of low Mach Euler; however, the literature regarding
finite element discretizations is lacking. Our approach
builds on the invariant domain preserving convex limiting schemes of
\citep{guermond_second_order_euler, guermond_invariant_2019, Maier2021,
kronbichler2025} and the invariant domain preserving explicit and IMEX
Runge--Kutta schemes of \citep{ERN_GUERMOND_I, ERN_GUERMOND_II}.

\subsection{Objectives}
The aim of this paper is to develop a numerical method
for the barotropic compressible Euler equations that is robust for all Mach
numbers. By this we mean that
\begin{itemize}
  \item the fully discrete predictor is invariant domain preserving for all
  Mach numbers; in particular, the density remains positive;
  \item the time step size is restricted only by the wave speeds of the
  restricted system and does not degrade as $\varepsilon\to 0$;
  \item the method is \textit{asymptotic preserving}: as $\varepsilon\to0$
  it reduces to a pressure correction method, i.e., a consistent
  approximation of the incompressible Euler equations.
\end{itemize}
These goals are attained with a predictor-corrector method: an explicit,
invariant domain preserving predictor solves the Euler equations with a
restricted pressure, and an implicit correction treats the acoustic part
through a linear elliptic problem for a pressure potential; both are
embedded into the IMEX Runge--Kutta schemes of \citep{ERN_GUERMOND_II}.
Our main contributions are a restricted pressure based on a maximal
allowed wave speed that yields an invariant domain preserving predictor
with a time step size independent of $\varepsilon$
(Section~\ref{subsubsec:definition_of_p_tilde}); a discrete flux treatment
that keeps the predictor invariant domain preserving while the acoustic
part is treated implicitly
(Section~\ref{subsec:assumptions_hyperbolic_solver}); and a graph
viscosity that restores the acoustic viscosity missing in the predictor
when the time step resolves the acoustic waves, scaled with a smoothness
indicator of the momentum so that the accuracy for smooth solutions is
retained (Definition~\ref{def:graph_viscosity}).

\subsection{Paper Organization}
The organization of this work is as follows: Section
\ref{sec:preliminaries} discusses the barotropic compressible Euler
equations, their low Mach limit and other properties relevant to the
development of the numerical method. Section \ref{sec:operator_splitting}
introduces the predictor-corrector technique that is used to solve the
barotropic compressible Euler equations at all Mach
numbers. Section \ref{sec:fully_discrete_scheme} discusses the fully
discrete numerical scheme and presents some theoretical results
about it. Section \ref{sec:numerical_results} introduces
the validation of the numerical scheme using various tests and benchmarks.

\section{Preliminaries}
\label{sec:preliminaries}
The compressible Euler equations are given by the following system of
equations
\begin{align}
  \label{eq:euler_equations}
  \begin{cases}
    \begin{aligned}
      \partial_t\rho \;+\; \nabla\cdot\bbm
      &\;=\; 0,
      \\[0.5em]
      \partial_t \bbm \;+\; \nabla\cdot\Big(\frac{1}{\rho}\bbm\otimes\bbm\Big)
      + \nabla p
      &\;=\; 0,
      \\[0.5em]
      \partial_t (\rho k) \;+\; \nabla\cdot\Big(\frac{\bbm}{\rho}\rho k\Big) \;+\;
      \frac{\bbm}{\rho}\cdot\nabla p
      & \;=\; 0.
    \end{aligned}
  \end{cases}
\end{align}
Here, $\rho(\bx,t)$ denotes the density, $\bbm(\bx,t)$ the momentum, and
the kinetic energy (density) is $\rho(\bx,t)
k(\bx,t)={\|\bbm\|_{\ell^2}^2}/{(2\rho)}$. Note that the last equation in
\eqref{eq:euler_equations} is redundant. Nevertheless, we keep it in the
system for the asymptotic expansion of the compressible Euler equations
performed in Section~\ref{subse:asymptotic_expansion}.

\subsection{Non-dimensionalization}
\label{subse:nondimensionalization}

We now outline a non-dimensionalization of system
\eqref{eq:euler_equations}, following
\citep{klein_semi-implicit_1995, meister_asymptotic_1999}. Let us
introduce a change of variables as follows:
\begin{align}
  \label{eq:rescaling}
  \begin{cases}
    {x^\ast}\,\hat{x} = x, \quad
    {t^\ast}\,\hat{t} = t,
    \\[0.5em]
    {\rho^\ast}\,\hat{\rho} = \rho, \quad
    {m^\ast}\,\hat{\bbm} = \bbm, \quad
    {p^\ast}\,\hat{p} = p, \quad
    {(\rho k)^\ast}\,\hat{\rho k} = \rho k,
  \end{cases}
\end{align}
where $.^\ast$ are yet to be chosen reference quantities. We now fix the
reference kinetic energy density scale by setting $(\rho k)^\ast =
(m^\ast)^2/\rho^\ast$ and introduce the \emph{Strouhal number} $\text{St}$
and \emph{Mach} number $\varepsilon$ as follows:
\begin{align}
  \label{eq:strouhal_mach}
  \text{St} := \frac{\rho^*x^*}{t^*m^*},
  \qquad
  \varepsilon^2 := \frac{(\rho k)^\ast}{p^\ast} = \frac{(m^\ast)^2}{\rho^\ast
  p^\ast}.
\end{align}
\begin{remark}
  For a barotropic equation of state $p = p(\rho)$, the sound speed is
  given by $a(\rho)^2 = \frac{\partial p}{\partial \rho}(\rho)$.
  Substituting the non-dimensionalized variables into the definition of $a$
  and rearranging, we see that $\rho^\ast(a^\ast)^2 \hat{a}^2 =
  p^{\ast}\frac{\partial \hat{p}}{\partial\hat{\rho}}(\hat{\rho})$, which
  implies the relation $p^\ast = \rho^\ast(a^\ast)^2$. The Mach number is
  thus the ratio of the reference velocity $m^\ast/\rho^\ast$ and the
  reference sound speed $a^\ast$,
  \begin{equation}
    \varepsilon^2 = \frac{(m^\ast)^2}{(\rho^\ast)^2 (a^\ast)^2}.
  \end{equation}
\end{remark}
Some algebra reveals:
\begin{lemma}
  In non-dimensional quantities \eqref{eq:rescaling} system
  \eqref{eq:euler_equations} reads
  \begin{align}
    \label{eq:euler_equations_rescaled_general}
    \begin{cases}
      \begin{aligned}
        \text{St}\,\partial_{\hat t}\hat\rho \;+\;
        \hat\nabla\cdot\hat\bbm
        &\;=\; 0,
        \\[0.5em]
        \text{St}\,\partial_{\hat t} \hat\bbm \;+\;
        \hat\nabla\cdot\Big(\frac{1}{\hat\rho}\hat\bbm
        \otimes\hat\bbm\Big) + \frac{1}{\varepsilon^2}\,\hat\nabla \hat p
        &\;=\; 0,
        \\[0.5em]
        \text{St}\,\partial_{\hat t} \hat{\rho k} \;+\;
        \hat\nabla\cdot\Big(\frac{\hat\bbm}{\hat\rho}\hat{\rho k}\Big) \;+\;
        \frac{1}{\varepsilon^2}\,\frac{\hat\bbm}{\hat \rho}\cdot\hat\nabla \hat p
        & \;=\; 0.
      \end{aligned}
    \end{cases}
  \end{align}
\end{lemma}
For ease of notation we drop the $\hat.$ notation in the following.
Furthermore, we fix the time scale by setting $\text{St}=1$
in \eqref{eq:euler_equations_rescaled_general}.

\subsection{Asymptotic expansion}
\label{subse:asymptotic_expansion}
For the sake of completeness we briefly review the formal
low Mach number asymptotics of \eqref{eq:euler_equations_rescaled_general};
see \citep{klein_semi-implicit_1995, meister_asymptotic_1999,
mueller_low-mach-number_1998} for details. Substituting $\bv=\bbm/\rho$,
performing an asymptotic expansion of all quantities in orders of
$\epsilon$, viz., $q=q_0+\varepsilon q_1 + \varepsilon^2 q_2 + \ldots$, and
collecting terms in \eqref{eq:euler_equations_rescaled_general} gives
$\nabla p_0 = \nabla p_1 = 0$ at the orders
$\varepsilon^{-2}$ and $\varepsilon^{-1}$, i.e., $p_0$ and $p_1$ are
constant in space. At order $\varepsilon^{0}$ we obtain
\begin{align}
  \mathcal{O}\big(\varepsilon^{0}\big)\;\sim\;
  \begin{cases}
    \begin{aligned}
      \partial_{t}\rho_0 \;+\; \nabla\cdot\bbm_0
      &\;=\; 0,
      \\[0.5em]
      \partial_{t} \bbm_0 \;+\; \nabla\cdot\Big(\frac{1}{\rho_0}\bbm_0
      \otimes\bbm_0\Big) + \nabla p_2
      &\;=\; 0,
      \\[0.5em]
      \partial_{t} (\rho_0 k_0) \;+\;
      \nabla\cdot\Big(\frac{\bbm_0}{\rho_0}\rho_0 k_0\Big) \;+\;
      \frac{\bbm_0}{\rho_0}\cdot\nabla p_2
      & \;=\; 0.
    \end{aligned}
  \end{cases}
  \label{eq:barotropic_Euler_O_1_system}
\end{align}
The system needs to be completed by finding a closure
that describes the pressures $p_0(t)$ and $p_2(\bx,t)$.
For the isentropic gas equation of state we have
$p_0=A\rho_0^{\gamma}$ for $A > 0$ and consequently $\rho_0=\rho_0(t)$ is
constant in space. Averaging the continuity equation over $\Omega$ then
gives the side condition
\begin{align*}
  \nabla\cdot\Big(\frac{\bbm_0}{\rho_0}\Big)
  \;=\;
  -\frac{1}{\rho_0(t)}\partial_t \rho_0(t)
  \;=\;
  -\frac{1}{|\Omega|}\int_{\partial\Omega}
  \bn\cdot\Big(\frac{\bbm_0}{\rho_0}\Big)\text{d}o_\bx,
\end{align*}
for which $p_2$ acts as a Lagrange multiplier. Assuming slip or periodic
boundary conditions on the velocity and dropping the order subscript, the
system reduces to the incompressible Euler equations
\begin{align}
  \begin{cases}
    \begin{aligned}
      \partial_{t} \bbm \;+\; \nabla\cdot\Big(\frac{1}{\rho}\bbm
      \otimes\bbm\Big) + \nabla p_2
      &\;=\; 0,
      \\[0.5em]
      \nabla\cdot\Big(\frac{\bbm}{\rho}\Big)
      &\;=\; 0.
    \end{aligned}
  \end{cases}
\end{align}
For a rigorous justification of this limit we refer to
\citep{Schochet_theory_of_low_mach_flows} and the references therein.

\subsection{Numerical issues in the low Mach limit}
\label{subsec:low_mach_numerical_issues}
The low Mach limit presents multiple challenges for standard explicit
techniques used for compressible
flows~\citep{klein_semi-implicit_1995,
guillard_behaviour_1999, GUILLARD2004655, degond_all_2011,
haack_all-speed_2012, Cordier_2012, Miczek2015, dimarco_study_2017,
herbin_low_2018, boscarino_all_2018, boscarino_high_2019,
goudon_asymptotic_2020, anandan_provably_2025}. In particular, upwinding
techniques that rely on numerical dissipation based on
wavespeed estimates particularly suffer at low Mach
numbers~\citep{guillard_behaviour_1999,
GUILLARD2004655}. The extreme wavespeeds of barotropic
compressible Euler in direction of a unit vector $\bn$
are given by:
\begin{equation}
  \lambda^{\pm}(\rho, \bbm; \bn) = \frac{\bbm\cdot\bn}{\rho} \pm \frac{a(\rho)}{\varepsilon},
\end{equation}
where $a(\rho)= \sqrt{p^{\prime}(\rho)}$ is the sound speed. Hence for
small $\varepsilon$, these schemes suffer from loss of accuracy and a CFL
condition $\tau = \mathcal{O}(\varepsilon h)$ where $h$ is the mesh size.
Additionally, it was shown in \citep{guillard_behaviour_1999} that
upwinding schemes support $O(\varepsilon)$ pressure
fluctuations, whereas the pressure fluctuations of the
continuous equations are of order $\varepsilon^2$. As a consequence, the
discrete solutions do not converge to solutions of the incompressible
equations as $\varepsilon\to0$~\citep{GUILLARD2004655,
dellacherie_analysis_2010}.


\section{Predictor-Corrector method}
\label{sec:operator_splitting}
This section presents our main contribution. We split the
pressure into a restricted pressure $\tilde{p}$ with bounded sound speed
and a stiff remainder. An explicit, invariant domain preserving predictor
advances the Euler equations with pressure $\tilde{p}$ under a CFL
condition independent of $\varepsilon$. A corrector then treats the
acoustic part implicitly by solving one linear, coercive elliptic problem
per stage; as $\varepsilon\to0$ it reduces to a pressure correction step.
The IMEX Runge--Kutta framework of \citep{ERN_GUERMOND_II} yields
high-order accuracy in time.
\subsection{Splitting Method}
The pressure gradient in
\eqref{eq:euler_equations_rescaled_general} scales like $\varepsilon^{-2}$
and the sound speed like $\varepsilon^{-1}$
(Section~\ref{subsec:low_mach_numerical_issues}), which results in
restrictive CFL conditions for small Mach numbers. In order to relieve
this restriction, we introduce a restricted pressure
$\tilde{p}(\rho)$, such that $\tilde{p}$ has a bounded speed of sound,
$\tilde{a}(\rho)$. Details on how $\tilde{p}$ is chosen are outlined in
Section \ref{subsubsec:definition_of_p_tilde}. Starting with
\eqref{eq:euler_equations_rescaled_general}, add and subtract
$\nabla\tilde{p}$ in the momentum equation to arrive at:
\begin{align}
  \label{eq:euler_equations_with_p_tilde}
  \begin{cases}
    \begin{aligned}
      \partial_t\rho
      \;+\;
      \nabla\cdot\bbm
      &\;=\; 0,
      \\[0.5em]
      \partial_t \bbm \;+\;
      \nabla\cdot\Big(\frac{1}{\rho}\bbm\otimes\bbm\Big)
      +\nabla \tilde{p} + \nabla\Big(\frac{1}{\varepsilon^2}p - \tilde{p}\Big)
      &\;=\; 0.
    \end{aligned}
  \end{cases}
\end{align}
We use \eqref{eq:euler_equations_with_p_tilde} as a starting point for the
numerical method.

\subsection{Time Discretization}
The time discretization of \eqref{eq:euler_equations_with_p_tilde} is now
discussed. The idea is to split \eqref{eq:euler_equations_with_p_tilde}
into a prediction step in which an invariant domain preserving method is
used to solve the Euler equations with pressure $\tilde{p}$ and a
correction step that implicitly treats the fast acoustic waves. To do this,
we employ an IDP-IMEX Runge--Kutta scheme as presented in
\citep{ERN_GUERMOND_II}. We first outline the first order approximation
then discuss how to achieve high order accuracy. Let $T >0$ be the final
time of approximation, $t_n$ the time at step $n$, and $\tau_n \mathrel{:=}
t_{n+1} - t_n$ the time step. In the following, we abuse notation and
simply denote the time step $\tau$. Given a state $\mathbf{U} = [\rho,
\bbm]$, define the following fluxes:
{\allowdisplaybreaks
\begin{align}
  \mathbf{F}(\mathbf{U})
  &\mathrel{:=}
  \begin{bmatrix}
    \bbm, \frac{1}{\rho}\bbm\otimes\bbm + \tilde{p}\,\mathbb{I}_d
  \end{bmatrix}^T,\notag\\[.5em]
  \mathbf{F}^{e}(\mathbf{U})
  &\mathrel{:=}
  \begin{bmatrix}
    \mathbf{0}, \frac{1}{\rho}\bbm\otimes\bbm
  \end{bmatrix}^T,
  \qquad
  \mathbf{F}^{i}(\mathbf{U}) :=
  \begin{bmatrix}
    \bbm, \tilde{p}\,\mathbb{I}_d
  \end{bmatrix}^T,\\[.5em]
  \mathbf{G}(\mathbf{U})
  &\mathrel{:=}
  \begin{bmatrix}
     \mathbf{0}, (\frac{1}{\varepsilon^2}p -\tilde{p})\mathbb{I}_d
  \end{bmatrix}^T,\notag
\end{align}}
where $\mathbb{I}_d$ is the $d\times d$ identity matrix. These fluxes have the following properties that are used below: the restricted pressure $\tilde{p}$ is used in
$\mathbf{F}$, and $\mathbf{F}(\mathbf{U}^n) + \mathbf{G}(\mathbf{U}^n)$
is the Euler flux with pressure $p$, whereas  $\mathbf{F}^e(\mathbf{U}^n) + \mathbf{F}^i(\mathbf{U}^n)$ is the Euler flux with pressure $\tilde{p}$.

\subsubsection{Low-order time discretization}
Given an initial state $\mathbf{U}^n = (\rho^n, \bbm^n)$, consider the
following semi-implicit update of \eqref{eq:euler_equations_with_p_tilde}:
\begin{equation}
	\label{eq:low_order_update}
	\frac{\mathbf{U}^{n+1} - \mathbf{U}^{n}}{\tau} =
	- \nabla\cdot\mathbf{F}^{e}(\mathbf{U}^{n})
	- \nabla\cdot(\mathbf{F}^{i}+\mathbf{G})(\mathbf{U}^{n+1}).
\end{equation}%
First, compute the following predictions, $\mathbf{W} = [\rho^w, \bbm^w]^T$, $\widetilde{\mathbf{W}} = [\tilde{\rho}^w, \tilde{\bbm}^w]^T$ by solving
\eqref{eq:euler_equations_with_p_tilde} with flux
$\mathbf{F}$ using explicit Euler:
\begin{align}
	\begin{cases}
		\begin{aligned}
			\mathbf{W}^{n+1} &= \mathbf{U}^n - \tau\nabla\cdot\mathbf{F}(\mathbf{U}^n),\\[.5em]
			\widetilde{\mathbf{W}}^{n+1} &= \mathbf{W}^{n+1} + \tau\nabla\cdot\mathbf{F}^i(\mathbf{U}^n).
		\end{aligned}
	\end{cases}
  \label{eq:euler_with_F}
\end{align}
Since $\tilde{p}$ has a speed of sound that is $O(\varepsilon^0)$, the CFL
condition resulting from using the flux $\mathbf{F}$ will be independent of the physical sound speed
and thus independent of $\varepsilon$. The term $\tau\nabla\cdot\mathbf{F}^i(\mathbf{U}^n)$ is added and subtracted from the update so that $\mathbf{W}^{n+1}$ lies in the invariant domain. On the semi-discrete level, this term cancels and $\widetilde{\mathbf{W}}^{n+1}$ is an approximation of the system
\begin{align}
	\begin{cases}
		\begin{aligned}
			\partial_t\rho
			&\;=\; 0,
			\\[0.5em]
			\partial_t \bbm \;+\; \nabla\cdot\Big(\frac{1}{\rho}\bbm\otimes\bbm\Big)
			&\;=\; 0.
		\end{aligned}
	\end{cases}
\end{align}
We now perform a
correction step in order to account for the acoustic waves not resolved in
\eqref{eq:euler_with_F} by solving the implicit system:
\begin{equation}
  \label{eq:correction_update}
  \mathbf{U}^{n+1}  = \widetilde{\mathbf{W}}^{n+1}
 - \tau\nabla\cdot(\mathbf{F}^{i}+\mathbf{G})(\mathbf{U}^{n+1}).
\end{equation}
Writing out the components of the above system gives:
\begin{align}
  \label{eq:semi_discrete_m_correction}
  \begin{cases}
    \begin{aligned}
  \rho^{n+1}
  &=
  \tilde{\rho}^w - \tau\nabla\cdot\bbm^{n+1},\\[.5em]
  \bbm^{n+1}
  &=
  \tilde{\bbm}^w -
  \tau\nabla(\underbrace{\frac{1}{\varepsilon^2}p^{n+1}}_{=:\,\phi^{n+1}}),
    \end{aligned}
  \end{cases}
\end{align}
where we have defined $\varepsilon^2\phi^{n+1} := p^{n+1}$, and analogously
$\varepsilon^2\phi^{w} := p^{w}$ for the predicted state. We derive an
elliptic equation for $\phi^{n+1}$ by taking the divergence of the momentum
equation and substituting the density equation to arrive at:
\begin{equation}
  \label{eq:intermediate_elliptic_equation}
  \frac{\rho^{n+1}-\tilde{\rho}^w}{\tau} - \tau\Delta\phi^{n+1} =
  -\nabla\cdot\tilde{\bbm}^w
\end{equation}
The density is related to $\phi^{n+1}$ using the following lemma:
\begin{lemma}\label{lem:relate_p_rho}
  Let $(\rho, \bbm)$ be a solution to
  \eqref{eq:euler_equations_rescaled_general} and suppose $p = p(\rho)$ is
  of class $C^1$. Then the following relation holds:
  \begin{equation}
    \label{eq:relation_rho_p}
    \partial_t \rho = -\nabla\cdot\bbm = \frac{\varepsilon^2}{a^2}\partial_t \frac{p}{\varepsilon^2}
  \end{equation}
\end{lemma}
\begin{proof}
  The first equality is nothing but the continuity equation. The second can
  be derived by taking the time derivative of the pressure to arrive at:
  \begin{equation}
    \frac{1}{\varepsilon^2}\frac{\partial p}{\partial t} =
    \frac{1}{\varepsilon^2}p'(\rho)\frac{\partial\rho}{\partial t}
    = -\frac{1}{\varepsilon^2}a^2\nabla\cdot\bbm
  \end{equation}
\end{proof}
Motivated by Lemma \ref{lem:relate_p_rho}, we linearize the equation of
state around $\rho^w$. We write $\rho^{n+1} - \tilde{\rho}^w = \rho^{n+1} - \rho^w - (\tilde{\rho}^w - \rho^w)$. Together with the definitions of $\phi^{n+1}$ and
$\phi^w$, this gives
\begin{equation*}
  \frac{\rho^{n+1}- \rho^w}{\tau} = \frac{1}{(a^w)^2}\frac{p^{n+1} - p^w}{\tau} =
  \frac{1}{(a^w)^2}\frac{\varepsilon^2(\phi^{n+1} - \phi^w)}{\tau}
\end{equation*}
where $a^w \mathrel{:=} a(\rho^w)$. Using this relation,
we rewrite the difference for the density in terms of the pressure and
multiply by $\tau$ to arrive at the following PDE
\begin{equation*}
  \frac{\varepsilon^2(\phi^{n+1} - \phi^w)}{(a^w)^2} -
  \tau^2\Delta\phi^{n+1} =
  -\tau\nabla\cdot\tilde{\bbm}^w + (\tilde{\rho}^w - \rho^w)
 \end{equation*}
Note that the first term on the left-hand side equals $(p^{n+1} -
p^w)/(a^w)^2$ and is formally of order $\varepsilon^2$; see
Section~\ref{subsec:structure_preservation}. It vanishes in the limit
$\varepsilon\to 0$, in which the equation reduces to a Poisson problem for
$\phi^{n+1}$. The boundary condition for $\phi^{n+1}$ is found by
multiplying the momentum equation \eqref{eq:semi_discrete_m_correction}
with the outward normal of the boundary, $\bn$. This gives the Neumann
boundary condition:
\begin{equation*}
  \partial_{\bn}\phi^{n+1}
  =
  -\frac{(\bbm^{n+1} - \tilde{\bbm}^w)\cdot\bn}{\tau}
\end{equation*}
The boundary conditions on $\bbm$ are accounted for in the initial
prediction step. For this reason, the correction step should not modify the
normal component of the momentum so the boundary condition reduces to
$\partial_{\bn}\phi^{n+1} = 0$. Hence, the
resulting elliptic pde and system of equations is given by
\begin{align}
  \label{eq:final_low_order_elliptic_equation}
  \begin{cases}
    \begin{aligned}
      \frac{\varepsilon^2(\phi^{n+1} - \phi^w)}{(a^w)^2}
      - \tau^2\Delta\phi^{n+1}
      &=
      -\tau\nabla\cdot\tilde{\bbm}^w + (\tilde{\rho}^w - \rho^w),\\[.5em]
    \partial_{\bn}\phi^{n+1} &= 0,\\[.5em]
       \bbm^{n+1} &= \tilde{\bbm}^w - \tau\nabla \phi^{n+1},\\[.5em]
       \rho^{n+1} &= \tilde{\rho}^w - \tau\nabla\cdot\bbm^{n+1}.
    \end{aligned}
  \end{cases}
\end{align}
\begin{remark}[ Incompressible limit]
  \label{rem:limiting_equations}
  In the incompressible limit $\varepsilon\to 0$, and
  assuming $\nabla\cdot\bbm^n = 0$, so that $\tilde{\rho}^w = \rho^w$, the first term of the
  elliptic equation in \eqref{eq:final_low_order_elliptic_equation}
  vanishes and \eqref{eq:final_low_order_elliptic_equation}, reduces to a
  pressure correction step:
  \begin{align}
    \label{eq:low_order_incompressible_limit}
    \begin{cases}
      \begin{aligned}
        -\tau^2\Delta\phi^{n+1} &= -\tau\nabla\cdot\tilde{\bbm}^w,
        \qquad \partial_{\bn}\phi^{n+1} = 0,\\[.5em]
        \bbm^{n+1} &= \tilde{\bbm}^w - \tau\nabla \phi^{n+1} ,\\[.5em]
        \rho^{n+1} &= \tilde{\rho}^w,
      \end{aligned}
    \end{cases}
  \end{align}
  where the last equation follows from the density update in
  \eqref{eq:final_low_order_elliptic_equation} and the fact that $\nabla\cdot\bbm^{n+1} = 0$.
\end{remark}
\begin{remark}[Small time-step sizes]
  \label{rem:small_time_step_limit}
  In the limit of small time-step sizes $\tau\to 0$, the Laplacian in
  \eqref{eq:final_low_order_elliptic_equation} is of higher order, so that
  \begin{equation*}
    \phi^{n+1} = \phi^w + \varepsilon^{-2}(a^w)^2(\tilde{\rho}^w - \rho^w) - \tau\varepsilon^{-2}(a^w)^2\nabla\cdot\tilde{\bbm}^w.
  \end{equation*}
  Substituting into the momentum and density updates yields to
  leading order in $\tau$ the explicit update
  \begin{align}
    \label{eq:low_order_small_time_step_limit}
    \begin{cases}
      \begin{aligned}
        \bbm^{n+1} &= \tilde{\bbm}^w - \tau\,\nabla\Big(\frac{1}{\varepsilon^2}p^w
        \Big),\\[.5em]
        \rho^{n+1} &= \tilde{\rho}^w - \tau\,\nabla\cdot\bbm^{n+1}.
      \end{aligned}
    \end{cases}
  \end{align}
  This is an explicit update with the stiff pressure gradient
  $\varepsilon^{-2}\nabla p^w$. In a regime dominated by
  \eqref{eq:low_order_small_time_step_limit} with small but finite
  $\varepsilon$ the scheme thus requires additional stabilization: the
  prediction step only provides the viscosity of the restricted wave speed.
  We add the missing part in the fully discrete scheme; see
  Definition~\ref{def:graph_viscosity}.
\end{remark}
Associated with \eqref{eq:final_low_order_elliptic_equation} is the
bilinear form $a_{\varepsilon}:H^1(\Omega)\times H^1(\Omega)\to \mathbb{R}$
for the left hand side and linear form $F_{\varepsilon}: H^1(\Omega)\to \mathbb{R}$ for
the right hand side defined by:
\begin{align}
  \label{eq:elliptic_bilinear_form}
  a_{\varepsilon}(u, v)
  &\;\mathrel{:=}\;
  \big(\frac{\varepsilon^2u}{(a^w)^2}, v\big)
  \;+\;
 \tau^2\big(\nabla u,\nabla v\big),\\[.5em]
  \label{eq:elliptic_right_hand_side}
  F_{\varepsilon}(v)
  &\;\mathrel{:=}\;
  -\tau\big(\nabla\cdot\tilde{\bbm}^w, v\big)
  \;+\;
  \big(\frac{\varepsilon^2\phi^w}{(a^w)^2}, v\big)
  \;+\;
   (\tilde{\rho}^w - \rho^w, v).
\end{align}

\begin{lemma}[Well-posedness]
  Suppose $\tilde{\bbm}^w \in H^{\text{div}}(\Omega)$, $\phi^w \in
  L^2(\Omega)$, $\rho^w, \tilde{\rho}^w \in L^{\infty}(\Omega)$ with $\rho^w \geq
  \rho^{\ast} > 0$. Let
  $a_{\varepsilon}:H^1(\Omega)\times H^1(\Omega)\to \mathbb{R}$ and
  $F_{\varepsilon}:H^1(\Omega)\to \mathbb{R}$ be defined by
  \eqref{eq:elliptic_bilinear_form} and \eqref{eq:elliptic_right_hand_side}
  respectively. Then for fixed $\varepsilon,\tau> 0$, the following
  problem: Find $\phi^{n+1} \in H^1(\Omega)$ such that
  \begin{equation}
    a_{\varepsilon}(\phi^{n+1}, v) = F_{\varepsilon}(v),\quad \forall v\in H^1(\Omega)
  \end{equation}
  is well posed.
\end{lemma}
\begin{proof}
  Set $\alpha := 1/(a^w)^2$. By assumption, $0 < \alpha_0 \leq \alpha \leq
  \alpha_1$ a.\,e.\ in $\Omega$ for some constants $\alpha_0, \alpha_1$,
  and thus
  \begin{gather*}
    \min(\varepsilon^2\alpha_0, \tau^2)\,\|u\|_{H^1(\Omega)}^2
    \;\leq\; a_{\varepsilon}(u,u),
    \\
    a_{\varepsilon}(u,v) \;\leq\;
    \max(\varepsilon^2\alpha_1, \tau^2)\,\|u\|_{H^1(\Omega)}\|v\|_{H^1(\Omega)}.
  \end{gather*}
  Hence $a_{\varepsilon}$ is a symmetric inner product on
  $H^1(\Omega)$ whose norm is equivalent to $\|\cdot\|_{H^1(\Omega)}$, and
  the claim follows from the Fr\'echet--Riesz representation theorem.
\end{proof}
%

\subsubsection{High-order time discretization}
To retain the invariant domain property at high order, we
use the invariant domain preserving (IDP) IMEX Runge--Kutta schemes of
\citep{ERN_GUERMOND_II} and summarize their construction for completeness.
Consider the $s$-stage IMEX Runge--Kutta method given
by the Butcher tableaus in
Table~\ref{tab:IMEX_butcher_tableaus}.
\begin{table}[t]
  \centering\small
  \begin{tabular}{@{}c|ccccc@{}}
    $c_1$& 0         &                &      & \\
    $c_2$& $a^e_{2,1}$  & 0        &      & \\
    $c_3$& $a^e_{3,1}$  & $a^e_{3,2} $ & 0   & \\
    $\vdots$& $\vdots$&   & $\ddots$ &  $\ddots$\\
    $c_s$& $a^e_{s,1}$ & $a^e_{s,2}$ & $\ldots$  & $a^e_{s,s-1}$ & 0\\\hline\noalign{\vspace{0.1em}}
    & $b^e_1$ & $b^e_2$ &  $\ldots$& $b^e_{s-1}$ & $b^e_{s}$ \\
  \end{tabular}
  \quad
  \begin{tabular}{@{}c|ccccc@{}}
    $c_1$& 0             &                   &              & \\
    $c_2$&     $a^i_{2,1}$  & $a^i_{2,2}$  &               & \\
    $c_3$&     $a^i_{3,1}$  & $a^i_{3,2} $ & $a^i_{3,3}$ & \\
    $\vdots$&  $\vdots$     &              & $\ddots$    &  $\ddots$\\
    $c_s$&      $a^i_{s,1}$  & $a^i_{s,2}$  & $\ldots$     & $a^i_{s,s-1}$ & $a^i_{s,s}$\\\hline\noalign{\vspace{0.1em}}
    &       $b^i_1$        & $b^i_2$      &  $\ldots$    & $b^i_{s-1}$   & $b^i_{s}$ \\
  \end{tabular}
  \caption{Butcher tableaus for an $s$-stage IMEX Runge--Kutta
  method: explicit (left) and implicit (right)}.
  \label{tab:IMEX_butcher_tableaus}
\end{table}
Here, the superscript $e$ indicates a weight corresponding to the explicit
tableau while a superscript $i$ corresponds to the implicit tableau. We
consider Runge--Kutta schemes in which the first stage
is fully explicit, meaning $a^e_{1,1} = a^i_{1,1} = 0$. This results in
$\mathbf{U}^{n,1} = \mathbf{U}^n$. We set $c_{s+1} := 1$,
$a^e_{s+1,k} := b^e_k$ and $a^i_{s+1,k} := b^i_k$, so that
$\mathbf{U}^{n+1} = \mathbf{U}^{n,s+1}$. For $l\in\{2:s+1\}$ let
$l^{\prime} < l$ be the earlier stage closest in time from below,
\begin{equation*}
  l^{\prime} \in \operatorname*{argmax}\big\{c_k : k\in\{1:l-1\},\ c_k < c_l\big\},
\end{equation*}
and define $\delta c_l := c_l - c_{l^{\prime}}$ and $\Delta c_{\max} :=
\max_{l\in\{2:s+1\}}\delta c_l$. Let $\tau^{\ast}$ be the maximal time step
for which an explicit Euler step is invariant domain preserving. Then the
$s$-stage IMEX Runge--Kutta scheme is invariant domain preserving for
$\tau\in(0, \tau^{\ast}/\Delta c_{\max}]$, see \citep[Thm
3.3]{ERN_GUERMOND_II}. We define the substep $\tau_l := \delta c_l\,\tau$
and the weights
\begin{equation*}
  w_{l,k}^e := \frac{a^e_{l,k} - a^e_{l^{\prime},k}}{\delta c_l},\quad
  w_{l,k}^i := \frac{a^i_{l,k} - a^i_{l^{\prime},k}}{\delta c_l},
  \qquad l\in\{2:s+1\},\ k\in\{1:l\}.
\end{equation*}

Recall that $\mathbf{F}+\mathbf{G} = \mathbf{F}^{e} + (\mathbf{F}^{i} +
\mathbf{G})$ is the Euler flux with pressure $p$. We treat $\mathbf{F}^{e}$
explicitly and $\mathbf{F}^{i}+\mathbf{G}$ implicitly. Subtracting the
update at stage $l^{\prime}$ from that at stage $l$ gives the incremental
update
\begin{equation}
  \label{eq:incremental_update}
  \mathbf{U}^{n,l} = \mathbf{U}^{n,l^{\prime}}
  - \tau_l\sum_{k=1}^{l-1} w^e_{l,k}\nabla\cdot\mathbf{F}^{e}(\mathbf{U}^{n,k})
  - \tau_l\sum_{k=1}^{l} w^i_{l,k}\nabla\cdot(\mathbf{F}^{i}+\mathbf{G})(\mathbf{U}^{n,k}).
\end{equation}%
We now proceed as follows. At each stage, first compute
a high order prediction, $\mathbf{W}^{n,l} = [\rho^{w,l},
\bbm^{w,l}]^T$, and $\widetilde{\mathbf{W}}^{n,l} =
[\tilde{\rho}^{w,l}, \tilde{\bbm}^{w,l}]^T$  by setting:
\begin{equation}
  \label{eq:high_order_prediction}
  \begin{cases}
    \begin{aligned}
      \mathbf{W}^{n,l}
      &:=
      \mathbf{U}^{n,l^{\prime}}
      - \tau_l\sum_{k=1}^{l-1} w^e_{l,k}\nabla\cdot\mathbf{F}^{e}(\mathbf{U}^{n,k})
      - \tau_l\nabla\cdot\mathbf{F}^{i}(\mathbf{U}^{n,l^{\prime}}),
      \\[.5em]
      \widetilde{\mathbf{W}}^{n,l}
      &:= \mathbf{W}^{n,l} + \tau_l\nabla\cdot\mathbf{F}^{i}(\mathbf{U}^{n,l^{\prime}}).
    \end{aligned}
  \end{cases}
\end{equation}
On the semi-discrete level, the term
$\tau_l\nabla\cdot\mathbf{F}^{i}(\mathbf{U}^{n,l^{\prime}})$ added in
$\mathbf{W}^{n,l}$ and subtracted again in $\widetilde{\mathbf{W}}^{n,l}$
cancels. It makes a difference for the fully discrete update, however, and
is crucial there: it renders $\mathbf{W}^{n,l}$ an invariant domain
preserving update of the Euler equations with pressure $\tilde{p}$, which
provides the graph viscosity and the bounds for the limiter; see
Section~\ref{subsec:assumptions_hyperbolic_solver} and
Definition~\ref{def:high_order_discrete_correction}. Then perform a high
order implicit correction by solving
\begin{equation}
  \label{eq:high_order_correction}
  \mathbf{U}^{n,l} + \tau_l w^i_{l,l}\nabla\cdot(\mathbf{F}^{i}+\mathbf{G})(\mathbf{U}^{n,l})
  =
  \widetilde{\mathbf{W}}^{n,l}
  - \tau_l\sum_{k=1}^{l-1}
  w^i_{l,k}\nabla\cdot(\mathbf{F}^{i}+\mathbf{G})(\mathbf{U}^{n,k}).
\end{equation}
For $l = s+1$ we have $w^i_{s+1,s+1} = 0$ and the correction is explicit.
For globally stiffly accurate (GSA) schemes the last rows of both tableaus
coincide with $b^e$ and $b^i$, hence $\mathbf{U}^{n+1} = \mathbf{U}^{n,s}$
and stage $s+1$ can be omitted.

For $l\in\{2:s+1\}$, we combine the data from previous states:
\begin{align*}
  \phi^{n,k} &:= \frac{1}{\varepsilon^2}p^{n,k},
  \\
  \delta\phi^{n,l-1} &:= \sum_{k=1}^{l-1}w_{l,k}^i \phi^{n,k},
  \quad\text{and}\quad
  \delta\bbm^{n,l-1} := \sum_{k=1}^{l-1}w_{l,k}^i\bbm^{n,k},
\end{align*}
We write the corresponding system of equations for the implicit correction
as follows:
\begin{equation*}
  \begin{cases}
    \begin{aligned}
      \rho^{n,l} + \tau_l w^i_{l,l}\nabla\cdot\bbm^{n,l}
      &=
      \tilde{\rho}^{w,l} - \tau_l \nabla\cdot\delta\bbm^{n,l-1},
      \\[.5em]
      \bbm^{n,l} + \tau_l\nabla\Phi^{n,l}
      &=
      \tilde{\bbm}^{w,l},
      \\[.5em]
      \Phi^{n,l} &\mathrel{:=} w_{l,l}^i \phi^{n,l} + \delta \phi^{n,l-1}.
    \end{aligned}
  \end{cases}
\end{equation*}
The derivation of an elliptic equation for $\Phi^{n,l}$ follows similarly
to that of the low order method. First, take the divergence of the momentum
equation and substitute it into the density equation to arrive at
\begin{equation*}
  \frac{\rho^{n,l} - \tilde{\rho}^{w,l}}{\tau_l} - \tau_l w_{l,l}^i\Delta\Phi^{n,l}
  =
  -\nabla\cdot\big(w_{l,l}^i\tilde{\bbm}^{w,l} + \delta\bbm^{n,l-1}\big).
\end{equation*}
We linearize the equation of state around the prediction
$\rho^{w,l}$, not around $\tilde{\rho}^{w,l}$. The
density is related back to $\Phi^{n,l}$ by again using
Lemma~\ref{lem:relate_p_rho}:
\begin{equation*}
  \rho^{n,l} - \rho^{w,l} = \frac{p^{n,l} - p^{w,l}}{(a^{w,l})^2}
  = \frac{\varepsilon^2(\Phi^{n,l} - \delta\phi^{n,l-1}
  - w^i_{l,l}\phi^{w,l})}{w^i_{l,l}(a^{w,l})^2},
\end{equation*}
where $a^{w,l} \mathrel{:=} a(\rho^{w,l})$ is the sound
speed after the prediction at stage $l$ and
$\varepsilon^2\phi^{w,l} := p^{w,l}$. We write $\rho^{n,l} -
\tilde{\rho}^{w,l} = (\rho^{n,l} - \rho^{w,l}) -
(\tilde{\rho}^{w,l} - \rho^{w,l})$, substitute, and
multiply by $\tau_l w^i_{l,l}$ to arrive at the final
update
\begin{align}
  \begin{cases}
    \begin{aligned}
      \frac{\varepsilon^2\Phi^{n,l}}{(a^{w,l})^2}  - (\tau_l w^i_{l,l})^2\Delta\Phi^{n,l}
      &=
      -\tau_l\nabla\cdot\big((w^i_{l,l})^2\tilde{\bbm}^{w,l} +
      w_{l,l}^i\delta\bbm^{n,l-1}\big)\\[.5em]
      &\quad+
      \frac{\varepsilon^2(\delta\phi^{n,l-1} + w_{l,l}^i\phi^{w,l})}{(a^{w,l})^2}
      + w_{l,l}^i(\tilde{\rho}^{w,l} - \rho^{w,l}),\\[.5em]
      \partial_{\bn}\Phi^{n,l} &= 0,\\[.5em]
      \bbm^{n,l} &= \tilde{\bbm}^{w,l} - \tau_l \nabla\Phi^{n,l},\\[.5em]
      \rho^{n,l} &= \tilde{\rho}^{w,l}
      - \tau_l\nabla\cdot\big(w^i_{l,l}\bbm^{n,l} +
      \delta\bbm^{n,l-1}\big),\\[.5em]
      \phi^{n,l} &= \frac{1}{w^{i}_{l,l}}\big(\Phi^{n,l}- \delta\phi^{n,l-1}\big).
    \end{aligned}
  \end{cases}
  \label{eq:high_order_elliptic_equation}
\end{align}
If $w^i_{l,l} = 0$, then $\Phi^{n,l} :=
\delta\phi^{n,l-1}$ and only the momentum and density updates are
performed.

\section{Fully discrete structure preserving discretization}
\label{sec:fully_discrete_scheme}
We now discretize the scheme of
Section~\ref{sec:operator_splitting} in space. The hyperbolic subsystem is
approximated with discontinuous and the potential with continuous
$\mathbb{Q}^1$ finite elements
(Section~\ref{subsec:finite_element_spaces}).
Section~\ref{subsec:assumptions_hyperbolic_solver} states the assumptions
on the hyperbolic solver and defines $\tilde{p}$,
Section~\ref{subsec:fully_discrete_correction} the fully discrete
correction step, summarized in Algorithm~\ref{alg:fully_discrete}, and
Section~\ref{subsec:structure_preservation} its conservation and asymptotic
preserving properties.
\subsection{Finite Element Spaces}
\label{subsec:finite_element_spaces}
Let $\mathcal{T}_h$ be a mesh of $\Omega$ consisting of
quadrilaterals ($d=2$) or hexahedra ($d=3$) with diffeomorphisms
$\mathbf{T}_K:\hat{K}\to K$ from the reference cell $\hat{K}=[0,1]^d$, and
let $\mathbb{Q}^1$ denote the polynomials of degree at most one in each
variable. The hyperbolic subsystem is approximated in the discontinuous
space $X_h$ and $\mathbf{X}_h := [X_h]^d$, the potential in the continuous
space $M_h$:
\begin{equation*}
  X_h := \big\{v_h\in L^2(\Omega) : v_h|_K\circ\mathbf{T}_K\in\mathbb{Q}^1(\hat{K})
  \ \forall K\in\mathcal{T}_h\big\},
  \qquad
  M_h := X_h\cap C^0(\overline{\Omega}).
\end{equation*}
Let $\{\chi_i\}_{i\in\mathcal{V}_X}$ and $\{z_k\}_{k\in\mathcal{V}_M}$ be
the nodal bases of $X_h$ and $M_h$, and $\bx_i$ the node of $\chi_i$. Both
are partitions of unity,
\begin{equation}
  \textstyle\sum_{i\in\mathcal{V}_X}\chi_i = 1 \text{ in } \Omega,
  \qquad
  \sum_{k\in\mathcal{V}_M} z_k = 1 \text{ in } \overline{\Omega}.
\end{equation}
We use $(\cdot,\cdot)$ for the $L^2(\Omega)$ inner product, $(\cdot,\cdot)_h$ and
$\langle\cdot,\cdot\rangle_{\partial\Omega,h}$ for nodal (Gauss--Lobatto)
quadrature in $\Omega$ and on $\partial\Omega$, and $m_i := (\chi_i,1)_h$ for
the lumped mass. For $i\in\mathcal{V}_X$ let $K_i :=
\operatorname{supp}(\chi_i)$ be the cell of $\chi_i$, and let
$\mathcal{I}(K) := \{j\in\mathcal{V}_X : \operatorname{supp}(\chi_j)\cap
K\neq\emptyset\}$. Divergences are discretized as in
\citep{guermond_invariant_2019, kronbichler2025} with
\begin{equation}
  \mathbf{c}_{ij} :=
  \begin{cases}
    \mathbf{c}_{ij}^{K_i} - \mathbf{c}_{ij}^{\partial K_i} & \text{if } j \in \mathcal{I}(K_i),\\
    \mathbf{c}_{ij}^{\partial K_i} & \text{otherwise},
  \end{cases}
\end{equation}
with $\mathbf{c}_{ij}^{K} := (\chi_i,\nabla\chi_j)_{K}$
and $\mathbf{c}_{ij}^{\partial K} := \frac{1}{2}\langle\chi_j\chi_i,\bn_{K}\rangle_{\partial
K}$, where $\bn_K$ is the outward unit
normal of $K$, and the stencil of $i$ is $\mathcal{I}(i) :=
\{j\in\mathcal{V}_X : \mathbf{c}_{ij}\neq\mathbf{0}\}$. We have
$\sum_{j\in\mathcal{I}(i)}\mathbf{c}_{ij} = \mathbf{0}$ for all
$i\in\mathcal{V}_X$ with $\bx_i\notin\partial\Omega$, and for periodic
boundaries $\sum_{j\in\mathcal{I}(i)}\mathbf{c}_{ij} = \mathbf{0}$ for all
$i\in\mathcal{V}_X$ and $\mathbf{c}_{ji} = -\mathbf{c}_{ij}$.
We define the discrete divergence of
$\bbm_h\in\mathbf{X}_h$ as follows:
\begin{equation*}
 (\mathrm{div}_h\bbm_h)_i :=
  \frac{1}{m_i}\sum_{j\in\mathcal{I}(i)}\bbm_j\cdot\mathbf{c}_{ij},
  \quad i\in\mathcal{V}_X.
\end{equation*}
For periodic boundaries, or if $\bbm_h\cdot\bn = 0$ on
$\partial\Omega$, it satisfies for any $\bbm_h\in\mathbf{X}_h$
\begin{equation}
  \label{eq:cij_weak_divergence}
  \big(\mathrm{div}_h\bbm_h, z_h\big)_h
  = -\big(\bbm_h,\nabla z_h\big)
  \quad\forall z_h\in M_h.
\end{equation}
\subsection{Hyperbolic solver}
\label{subsec:assumptions_hyperbolic_solver}
The prediction $\mathbf{W}^{n,l}$ in
\eqref{eq:high_order_prediction} is computed with the invariant domain
preserving convex limiting scheme of \citep{guermond_second_order_euler,
guermond_invariant_2019, Maier2021, kronbichler2025} for the Euler
equations with pressure $\tilde{p}$. We briefly recall its structure. The
low-order update reads, cf.~\citep[Eq.~(3.1)]{guermond_second_order_euler},
\citep[Eq.~(13)]{kronbichler2025},
\begin{equation}
  \label{eq:low_order_hyperbolic_update}
  m_i\frac{\mathbf{W}^{L,l}_i - \mathbf{U}^{n,l'}_i}{\tau_l}
  =
  -\sum_{j\in\mathcal{I}(i)}\mathbf{F}(\mathbf{U}^{n,l'}_j)\mathbf{c}_{ij}
  + \sum_{j\in\mathcal{I}(i)\setminus\{i\}}\tilde{d}_{ij}
  \big(\mathbf{U}^{n,l'}_j - \mathbf{U}^{n,l'}_i\big),
\end{equation}
with the graph viscosity $\tilde{d}_{ij} := \max(\tilde{\lambda}_{ij},
\tilde{\lambda}_{ji})\|\mathbf{c}_{ij}\|_{\ell^2}$,
cf.~\citep[Eq.~(3.2)]{guermond_second_order_euler},
\citep[Eq.~(14)]{kronbichler2025}. Here, with $\bn_{ij} :=
\bc_{ij}/\|\bc_{ij}\|_{\ell^2}$,
\begin{equation}
  \label{eq:redefine_lambda}
  \begin{aligned}
    \tilde{\lambda}_{ij} &:= \max\big(\tilde{\lambda}_{\max}(\mathbf{U}^{n,l'}_i;
    \bn_{ij}), \tilde{\lambda}_{\max}(\mathbf{U}^{n,l'}_j; \bn_{ij})\big),
    \\
    \tilde{\lambda}_{\max}(\mathbf{U}; \bn) &:= \frac{|\bbm\cdot\bn|}{\rho}
    + \max\big(\tilde{a}(\rho), a(\rho)\big),
  \end{aligned}
\end{equation}
is an upper bound on the maximal wave speed of the one-dimensional Riemann
problem with states $\mathbf{U}^{n,l'}_i$, $\mathbf{U}^{n,l'}_j$ in
direction $\bn_{ij}$ for the Euler equations with pressure $\tilde{p}$ and
sound speed $\max(\tilde{a}, a)$; see
Section~\ref{subsubsec:definition_of_p_tilde} for $\tilde{a}$ and the
lower bound $a$. Under the CFL condition $\tau_l\le\min_i
m_i/(2\sum_{j\neq i}\tilde{d}_{ij})$ each $\mathbf{W}^{L,l}_i$ is a convex
combination of $\mathbf{U}^{n,l'}_i$ and of bar states of the Riemann
problems, hence lies in the invariant domain, see \citep[Eq.~(3.9) and
Thm.~3.3]{guermond_second_order_euler}, \citep[Eqs.~(20),
(23)]{kronbichler2025}; in particular $\rho^{L,l}_i > 0$. The high-order
update is written as, cf.~\citep[Eq.~(4.5)]{guermond_second_order_euler},
\citep[Eqs.~(36), (37)]{kronbichler2025},
\begin{equation*}
  \mathbf{W}^{n,l}_i = \mathbf{W}^{L,l}_i
  + \frac{\tau_l}{m_i}\sum_{j\in\mathcal{I}(i)}\ell_{ij}\mathbf{P}_{ij},
\end{equation*}
where $\mathbf{P}_{ij} = -\mathbf{P}_{ji}$ is the difference between a
high-order and the low-order flux, and the limiter coefficients $\ell_{ij}
= \ell_{ji}\in[0,1]$ are chosen as large as possible such that
$\mathbf{W}^{n,l}_i$ satisfies local bounds on the density and the velocity
computed from the bar states, see \citep[Eq.~(4.7) and
Lemma~4.4]{guermond_second_order_euler},
\citep[Sect.~5.4]{kronbichler2025}. As in
\citep[Sec.~4.7]{guermond_second_order_euler}, the bounds are relaxed by a
window that vanishes for smooth solutions as the mesh is refined. Thus
$\rho^{n,l}_i > 0$, and for periodic or slip boundary conditions the update
is conservative,
\begin{equation*}
  \sum_{i\in\mathcal{V}_X}m_i\mathbf{W}^{n,l}_i
  =
  \sum_{i\in\mathcal{V}_X}m_i\mathbf{U}^{n,l'}_i.
\end{equation*}

\paragraph{Discrete flux treatment}
We deviate from \citep{guermond_second_order_euler,
kronbichler2025} in the fluxes entering the update. The low-order update
\eqref{eq:low_order_hyperbolic_update} uses the full flux $\mathbf{F} =
\mathbf{F}^{e} + \mathbf{F}^{i}$ at stage $l'$, whereas $\mathbf{P}_{ij}$
is built from $\mathbf{F}^{e}$ alone,
\begin{equation*}
  \mathbf{P}_{ij}
  = -\sum_{k=1}^{l-1} w^e_{l,k}\big(\mathbf{F}^{e}(\mathbf{U}^{n,k}_i)
  + \mathbf{F}^{e}(\mathbf{U}^{n,k}_j)\big)\mathbf{c}_{ij}
  + \big(\mathbf{F}^{e}(\mathbf{U}^{n,l'}_i)
  + \mathbf{F}^{e}(\mathbf{U}^{n,l'}_j)\big)\mathbf{c}_{ij}
  + \ldots,
\end{equation*}
where the dots denote the viscosity and mass matrix terms of
\citep[Eq.~(4.5)]{guermond_second_order_euler},
\citep[Eq.~(35)]{kronbichler2025}. Hence
$\mathbf{F}^{i}(\mathbf{U}^{n,l'})$ enters $\mathbf{W}^{n,l}$ only through
the low-order update and is not affected by the limiter: the removal step
in Definition~\ref{def:high_order_discrete_correction} subtracts it exactly
for any choice of $\ell_{ij}$, and the correction step treats
$\mathbf{F}^{i} + \mathbf{G}$ implicitly.
\subsubsection{Choosing $\tilde{p}$}\label{subsubsec:definition_of_p_tilde}
The restricted pressure $\tilde{p}$ replaces the
rescaled pressure $\frac{1}{\varepsilon^2}p$ of
\eqref{eq:euler_equations_with_p_tilde}, whose sound speed is the acoustic
sound speed $\frac{1}{\varepsilon}a(\rho)$ with $a(\rho) =
\sqrt{p'(\rho)}$. It coincides with $\frac{1}{\varepsilon^2}p$ where
$\frac{1}{\varepsilon}a$ is below a cutoff $a_{\max}$ and continues
isothermally above it. We assume that $a$ is nondecreasing, let
$\rho^{\ast}$ be given by $\frac{1}{\varepsilon}a(\rho^{\ast}) = a_{\max}$,
and set
\begin{equation}
  \tilde{p}(\rho) :=
  \begin{cases}
    \frac{1}{\varepsilon^2}p(\rho) & \rho\le\rho^{\ast},\\
    c^2\rho & \rho>\rho^{\ast},
  \end{cases}
  \qquad
  c^2 := \frac{p(\rho^{\ast})}{\varepsilon^2\rho^{\ast}}.
\end{equation}
Then $\tilde{p}$ is continuous and $\tilde{p}\le\frac{1}{\varepsilon^2}p$.
The induced sound speed and specific internal energy are
\begin{equation}
  \tilde{a}(\rho) :=
  \begin{cases}
    \frac{1}{\varepsilon}a(\rho) & \rho\le\rho^{\ast},\\
    c & \rho>\rho^{\ast},
  \end{cases}
  \qquad
  \tilde{e}(\rho) :=
  \begin{cases}
    \frac{1}{\varepsilon^2}e(\rho) & \rho\le\rho^{\ast},\\
    \frac{1}{\varepsilon^2}e(\rho^{\ast}) + c^2\ln(\rho/\rho^{\ast})
    & \rho>\rho^{\ast},
  \end{cases}
\end{equation}
and $\tilde{a}\le a_{\max}$. For the isentropic law $p = A\rho^{\gamma}$ we
obtain $c^2 = a_{\max}^2/\gamma$, i.e., $\tilde{p} =
\frac{\rho}{\gamma}\min(\frac{1}{\varepsilon^2}a^2(\rho), a_{\max}^2)$.
Since we formally also allow $a_{\max} = 0$, i.e., $\tilde{p}\equiv 0$ and
$\tilde{a}\equiv 0$, we follow \citep{boscarino_all_2018}: the wave speed
estimate \eqref{eq:redefine_lambda} uses the sound speed $\max(\tilde{a},
a)$, i.e., $\varepsilon$ times the acoustic sound speed as a lower bound.
This keeps the graph viscosity positive and the time step size bounded for
flows at rest, independently of $a_{\max}$.
\subsection{Fully Discrete Correction Scheme}
\label{subsec:fully_discrete_correction}
We now state the fully discrete counterpart of the
correction step \eqref{eq:high_order_correction},
\eqref{eq:high_order_elliptic_equation}; the low-order scheme of
Section~\ref{sec:operator_splitting} is the special case IMEX(1,1). We use the following notation. We denote by $m^{M}_k$ the lumped
masses of $M_h$ and by $\Pi_{\mathbb{M}_h}$ the nodal projection onto
$M_h$,
\begin{equation*}
  m^{M}_k := (1, z_k)_h,
  \qquad
  (\Pi_{\mathbb{M}_h}g)_k := \frac{(g, z_k)_h}{m^{M}_k},
  \qquad k\in\mathcal{V}_M.
\end{equation*}
Finally,
we solve the projection step in the form of a Darcy problem
\citep{Guermond_Darcy_1996, Guermond_Projection_Approx} with a lumped mass
matrix \citep{gresho_theory_1990}, which leads to the bilinear form
$\mathcal{L}_h:M_h\times M_h\to\mathbb{R}$,
\begin{equation*}
  \mathcal{L}_h(\Phi_h,z_h) :=
  \sum_{i\in\mathcal{V}_X}\frac{1}{m_i}
  \big(\nabla\Phi_h,\boldsymbol{\chi}_i\big)_{K_i}\cdot
  \big(\nabla z_h,\boldsymbol{\chi}_i\big)_{K_i}.
\end{equation*}

\begin{definition}[Fully discrete correction step]
  \label{def:high_order_discrete_correction}
  Let $\mathbf{U}^{n,k}_h$, $k<l$, the stage data $\phi^{n,k}_h\in M_h$,
  and the prediction $\mathbf{W}^{n,l}_h = [\rho^{w,l}_h, \bbm^{w,l}_h]^T$
  of Section~\ref{subsec:assumptions_hyperbolic_solver} be given, with
  $\phi^{n,1}_h := \Pi_{\mathbb{M}_h}(\frac{1}{\varepsilon^2}p^n_h)$. Set
  $\delta\phi^{n,l-1}_h := \sum_{k<l}w^i_{l,k}\phi^{n,k}_h$,
  $\delta\bbm^{n,l-1}_h := \sum_{k<l}w^i_{l,k}\bbm^{n,k}_h$, and
  \begin{equation}
    \label{eq:discrete_removal}
    \tilde{\mathbf{W}}^{n,l}_i = [\tilde{\rho}^{w,l}_i, \tilde{\bbm}^{w,l}_i]^T
    := \mathbf{W}^{n,l}_i + \frac{\tau_l}{m_i}\sum_{j\in\mathcal{I}(i)}
    \big(\mathbf{F}^{i}(\mathbf{U}^{n,l'}_i)
    + \mathbf{F}^{i}(\mathbf{U}^{n,l'}_j)\big)\mathbf{c}_{ij},
  \end{equation}
  followed by the boundary conditions on $\tilde{\bbm}^{w,l}_i$. If
  $w^i_{l,l}\neq 0$, find $\Phi^{n,l}_h\in M_h$ such that for all $z_h\in
  M_h$
  \begin{multline}
    \label{eq:discrete_high_order_elliptic}
    \Big(\varepsilon^2\frac{\Phi^{n,l}_h}{a(\Pi_{\mathbb{M}_h}\rho_h^{w,l})^2}, z_h\Big)_h
    + (\tau_l w_{l,l}^i)^2\mathcal{L}_h\big(\Phi_h^{n,l},z_h\big)
    \\
    = \tau_l w_{l,l}^i\Big[\big(\mathbf{q}_h, \nabla z_h\big)
    - \big\langle\mathbf{q}_h\cdot\bn, z_h\big\rangle_{\partial\Omega}\Big]
    \\
    +
    \varepsilon^2\Big(
    \frac{w_{l,l}^i\frac{1}{\varepsilon^2}p(\Pi_{\mathbb{M}_h}\rho^{w,l}_h)
    + \delta\phi_h^{n,l-1}}{a(\Pi_{\mathbb{M}_h}\rho_h^{w,l})^2}, z_h\Big)_h
    \\
    + w_{l,l}^i\big(\tilde{\rho}_h^{w,l} - \rho_h^{w,l}, z_h\big)_h,
  \end{multline}
  with $\mathbf{q}_h := w^i_{l,l}\tilde{\bbm}_{h}^{w,l} +
  \delta\bbm_h^{n,l-1}$, and set $\phi^{n,l}_h := (\Phi^{n,l}_h -
  \delta\phi^{n,l-1}_h)/w^i_{l,l}$; otherwise set $\Phi^{n,l}_h :=
  \delta\phi^{n,l-1}_h$. Then, for all $i\in\mathcal{V}_X$,
  \begin{equation}
    \label{eq:correction_update_discrete}
    \begin{cases}
      \begin{aligned}
        \bbm^{n,l}_i &:= \tilde{\bbm}^{w,l}_i
        - \frac{\tau_l}{m_i}\big(\nabla\Phi^{n,l}_h, \boldsymbol{\chi}_i\big)_{K_i},
        \\
        \rho^{n,l}_i &:= \tilde{\rho}^{w,l}_i + R_h(\bx_i),
      \end{aligned}
    \end{cases}
  \end{equation}
  where $R_h = \sum_{k\in\mathcal{V}_M}R_k z_k\in M_h$ is given by $m^{M}_k
  R_k := \tau_l\big[(\mathbf{q}^{n,l}_h, \nabla z_k) -
  \langle\mathbf{q}^{n,l}_h\cdot\bn, z_k\rangle_{\partial\Omega}\big]$
  with $\mathbf{q}^{n,l}_h := w^i_{l,l}\bbm^{n,l}_h +
  \delta\bbm^{n,l-1}_h$.
\end{definition}
\begin{algorithm}[t]
  \caption{Fully discrete scheme: one time step from
  $t_n$ to $t_{n+1}$}
  \label{alg:fully_discrete}
  Input: $\mathbf{U}^{n}_h$. Set $\mathbf{U}^{n,1}_h = \mathbf{U}^{n}_h$ and
  $\phi^{n,1}_h = \Pi_{\mathbb{M}_h}(\frac{1}{\varepsilon^2}p^n_h)$.
  For $l = 2,\ldots,s+1$:
  \begin{enumerate}
    \item[1.] Hyperbolic update: compute $\mathbf{W}^{n,l}_h$ from
      $\mathbf{U}^{n,l'}_h$. The low-order update uses the flux
      $\mathbf{F}$, the high-order flux and the limiter use
      $\mathbf{F}^{e}$ with the weights $w^e_{l,k}$.
    \item[2.] Remove the implicit flux of stage $l'$: compute
      $\tilde{\mathbf{W}}^{n,l}_h$ as in
      Definition~\ref{def:high_order_discrete_correction} and apply the
      boundary conditions to $\tilde{\bbm}^{w,l}_h$.
    \item[3.] Stage data: $\delta\phi^{n,l-1}_h$, $\delta\bbm^{n,l-1}_h$,
      $\frac{1}{\varepsilon^2}p(\Pi_{\mathbb{M}_h}\rho^{w,l}_h)$, and
      $a(\Pi_{\mathbb{M}_h}\rho_h^{w,l})^2$.
    \item[4.] If $w^i_{l,l}\neq 0$, solve
      \eqref{eq:discrete_high_order_elliptic} for $\Phi^{n,l}_h$;
      otherwise set $\Phi^{n,l}_h = \delta\phi^{n,l-1}_h$.
    \item[5.] Update $\bbm^{n,l}_h$, then $\rho^{n,l}_h$ through $R_h$,
      and, if $w^i_{l,l}\neq 0$, $\phi^{n,l}_h$ as in
      Definition~\ref{def:high_order_discrete_correction}.
    \item[6.] Optionally, compute the indicator $\alpha_i$ from
      $\bbm^{n,l}_h$ and apply the graph viscosity
      \eqref{eq:update_discrete_stabilized} of
      Definition~\ref{def:graph_viscosity} to $\mathbf{U}^{n,l}_h$.
  \end{enumerate}
  Output: $\mathbf{U}^{n+1}_h = \mathbf{U}^{n,s+1}_h$.
\end{algorithm}
For periodic boundaries we have
$\sum_{j\in\mathcal{I}(i)}\mathbf{c}_{ij}=\mathbf{0}$, so that the density
component of \eqref{eq:discrete_removal} reads $\tilde{\rho}^{w,l}_i =
\rho^{w,l}_i + \tau_l\big(\mathrm{div}_h\bbm^{n,l'}_h\big)_i$.
Since the nodal quadrature weights $m^{M}_k$ are positive and
$\mathcal{L}_h(z_h,z_h)\ge0$, the bilinear
form on the left-hand side of \eqref{eq:discrete_high_order_elliptic} is
symmetric and positive definite on $M_h$ for $\varepsilon > 0$, so that
\eqref{eq:discrete_high_order_elliptic} has a unique solution. The fully
discrete scheme is summarized in Algorithm~\ref{alg:fully_discrete}.
In a regime dominated by \eqref{eq:low_order_small_time_step_limit} we
stabilize the corrected state with a graph viscosity. It is scaled with a
smoothness indicator of the momentum in order to retain the accuracy of the
high-order scheme for smooth solutions.
\begin{definition}[Graph viscosity]
  \label{def:graph_viscosity}
  Let
  \begin{align}
    \label{eq:stabilization_graph_viscosity}
    \begin{cases}
      \begin{aligned}
        \;d_{ij}^{({\mathrm P})} &:= \big(\lambda_{ij} - \tilde{\lambda}_{ij}\big)
        \max\big(0, 1 - \max(C_i, C_j)\big)\,
        \max(\alpha_i, \alpha_j)\,\|\bc_{ij}\|_{\ell^2},
        \\[.5em]
        C_i &:= \frac{\tau_l}{m_i}\sum_{j\neq i}
        \lambda_{ij}\,\|\bc_{ij}\|_{\ell^2},
        \qquad
        \alpha_i := \frac{\max(0, \beta_i - \alpha_0)}{1 - \alpha_0},
        \\[.5em]
        \beta_i &:= \max_{k=1,\ldots,d}\,
        \min\bigg(1,\,
        \frac{\big|D^2_{i,k} - \operatorname{minmod}_{j\in\mathcal{I}^2(i)} D^2_{j,k}\big|}
        {D^1_{i,k}}\bigg),
      \end{aligned}
    \end{cases}
  \end{align}
  where the wave speeds of the prediction step, see
  \eqref{eq:redefine_lambda}, and of the full system are evaluated at
  $\mathbf{U}^n$,
  \begin{align*}
    \tilde{\lambda}_{ij} &:= \max\big(\tilde{\lambda}_{\max}(\mathbf{U}^n_i;
    \bn_{ij}), \tilde{\lambda}_{\max}(\mathbf{U}^n_j; \bn_{ij})\big),
    \\
    \lambda_{ij} &:= \max\big(\lambda_{\max}(\mathbf{U}^n_i; \bn_{ij}),
    \lambda_{\max}(\mathbf{U}^n_j; \bn_{ij})\big),
    \\
    \tilde{\lambda}_{\max}(\mathbf{U}; \bn) &= \frac{|\bbm\cdot\bn|}{\rho}
    + \max\big(\tilde{a}(\rho), a(\rho)\big),
    \qquad
    \lambda_{\max}(\mathbf{U}; \bn) := \frac{|\bbm\cdot\bn|}{\rho}
    + \frac{1}{\varepsilon}a(\rho).
  \end{align*}
  The indicator $\alpha_i\in[0,1]$ is a smoothness indicator in the spirit
  of \citep{jameson_schmidt_turkel_1981} and
  \citep[Sec.~3.3]{guermond_second_order_euler}, with the minmod relaxation
  of \citep[Sec.~4.7]{guermond_second_order_euler} applied to its
  numerator. It is computed from the
  components $m^{n,l}_{i,k}$, $k=1,\ldots,d$, of the momentum of the
  corrected state $\mathbf{U}^{n,l}_i$ with the averaged differences
  \begin{equation*}
    D^2_{i,k} := \frac{1}{|\mathcal{I}(i)|-1}\sum_{j\in\mathcal{I}(i)}
    \big(m^{n,l}_{j,k} - m^{n,l}_{i,k}\big),
    \qquad
    D^1_{i,k} := \frac{1}{|\mathcal{I}(i)|-1}\sum_{j\in\mathcal{I}(i)}
    \big|m^{n,l}_{j,k} - m^{n,l}_{i,k}\big|.
  \end{equation*}
  Here, $\mathcal{I}^2(i) := \bigcup_{j\in\mathcal{I}(i)}\mathcal{I}(j)$,
  the minmod of a set of numbers is its minimum if all are positive, its
  maximum if all are negative, and zero otherwise, $\beta_i := 0$ if
  $D^1_{i,k}$ vanishes for all $k$, and $\alpha_0\in[0,1)$ is a threshold;
  we use $\alpha_0 = 0.1$.
  The corrected state of \eqref{eq:correction_update_discrete} with
  stabilization reads
  \begin{equation}
    \label{eq:update_discrete_stabilized}
    \mathbf{U}^{n,l}_i \leftarrow \mathbf{U}^{n,l}_i
    + \frac{\tau_l}{m_i}\sum_{j\neq i}
    d_{ij}^{({\mathrm P})}\big(\mathbf{U}^{n,l}_j - \mathbf{U}^{n,l}_i\big).
  \end{equation}
\end{definition}
$C_i$ corresponds to an acoustic CFL number: for $C_i\to 0$ we end up in
regime \eqref{eq:low_order_small_time_step_limit} and, for $\alpha_i =
\alpha_j = 1$, the viscosity $d_{ij}^{({\mathrm P})}$ restores the
full-speed viscosity missing in the prediction step; for $C_i\geq 1$ we are
approaching the incompressible limit
\eqref{eq:low_order_incompressible_limit}, and the graph viscosity
vanishes. Since $\alpha_i\leq 1$ we have
$\frac{\tau_l}{m_i}\sum_{j\neq i} d_{ij}^{({\mathrm P})} \leq C_i(1 - C_i)
\leq 1/4$, so that \eqref{eq:update_discrete_stabilized} is a convex
combination of the states $\mathbf{U}^{n,l}_j$, $j\in\mathcal{I}(i)$.
%
\subsection{Structure preservation}\label{subsec:structure_preservation}
We now discuss the structure
preservation properties of the scheme.
\begin{lemma}[Conservation]
  \label{lem:conservation}
  Assuming periodic boundary conditions, the prediction and correction
  steps, and hence the predictor-corrector method, are conservative:
  \begin{equation*}
    \sum_{i\in\mathcal{V}_X} m_i\mathbf{U}_i^{n+1}
    =
    \sum_{i\in\mathcal{V}_X} m_i\mathbf{U}_i^{n}.
  \end{equation*}
\end{lemma}
\begin{proof}
  See \citep{guermond_second_order_euler, guermond_invariant_2019,
  kronbichler2025}. For the correction step, test with $z_h = 1$ and use
  $\sum_{i}\boldsymbol{\chi}_i = 1$.
\end{proof}
\begin{proposition}[Asymptotic Preservation]\label{prop:asymptotic_preservation}
  Assume periodic boundary conditions and well-prepared initial data:
   \begin{equation}
     \label{eq:discrete_well_prepared_data}
    \begin{cases}
      \rho_h(\bx,0) = \rho_h^{\ast} + \varepsilon^2\rho_2(\bx,0)\\[.5em]
      \bbm_h(\bx,0) = \rho_h^{\ast}\bv_{0,h}^{\ast}\\[.5em]
      \big(\bv_{0,h}^{\ast}, \nabla z_h\big) = 0, \quad \forall z_h\in M_h.
    \end{cases}
  \end{equation}
  where $\rho^{\ast}$ is constant. Additionally, assume $w^i_{l,l}\neq 0$ for
  $l\in\{2:s\}$. If the IMEX scheme is globally
  stiffly accurate, the update
  scheme of Definition~\ref{def:high_order_discrete_correction} is asymptotic
  preserving: as $\varepsilon\to 0$ the scheme reduces to an
  approximation of the incompressible Euler equations.
  More precisely, expanding in powers of $\varepsilon$, the
  leading order (indexed by $0$) satisfies for all
  $n\geq 0$ and $l\in\{2:s\}$
  \begin{equation*}
    \rho^{n,l}_{0,h} = \rho^{\ast}_h,
    \qquad
    \phi^{n,l}_{0,h} = p(\rho^{\ast}_h),
    \qquad
    \big(\bbm^{n,l}_{0,h},\nabla z_h\big) = 0
    \quad\forall z_h\in M_h,
  \end{equation*}
  and $\bbm^{n,l}_{0,h}$ is given by
  \eqref{eq:correction_update_discrete} with $\Phi^{n,l}_{2,h}\in M_h$
  solving the pressure equation
  \begin{equation*}
    \tau_l\mathcal{L}_h\big(\Phi^{n,l}_{2,h},z_h\big)
    = \big(\tilde{\bbm}^{w,l}_{0,h},\nabla z_h\big)
    \quad\forall z_h\in M_h.
  \end{equation*}
  In particular, this holds for $\mathbf{U}^{n+1}_h$.
\end{proposition}
\begin{proof}
  Assume $\rho^{n}_{0,h} = \rho^{\ast}_h$ and that
  $\bbm^{n}_{0,h}$ is weakly incompressible; for $n=0$ this is
  \eqref{eq:discrete_well_prepared_data}.
  We first show that the intermediate stages are
  asymptotic preserving: taking $l = 2$ and performing an asymptotic expansion for each variable in the hyperbolic update, the prediction step yields $\tilde{\rho}_{0,h}^{w,l} = \rho_h^{\ast}$ and,
  by \eqref{eq:discrete_removal} and \eqref{eq:cij_weak_divergence},
  \begin{align*}
    m^M_k\Pi_{\mathbb{M}_h}(\rho_{0,h}^{w,l})
    &= \big(\rho^{w,l}_{0,h}, z_k\big)_h\\[.5em]
    &\stackrel{\eqref{eq:discrete_removal}}{=} \big(\rho^{\ast}_h, z_k\big)_h
    - \tau_l\big(\mathrm{div}_h\bbm^{n}_{0,h}, z_k\big)_h\\[.5em]
    &\stackrel{\eqref{eq:cij_weak_divergence}}{=} \big(\rho^{\ast}_h, z_k\big)_h
    + \tau_l\big(\bbm^{n}_{0,h}, \nabla z_k\big)\\[.5 em]
    &= (\rho_h^{\ast}, z_k)_h\\[.5em]
    &= m^M_k\,\rho^{\ast}_h
  \end{align*}
  for all $k\in\mathcal{V}_M$, since $\bbm^{n}_{0,h}$ is weakly
  incompressible by assumption. Hence
  $\Pi_{\mathbb{M}_h}\rho^{w,l}_{0,h} = \rho^{\ast}_h$. Thus,
  $p(\Pi_{\mathbb{M}_h}\rho^{w,l}_{0,h})$ is constant. Under the assumption of
  periodic boundary conditions, inserting $\Phi^{n,l}_h =
  w^i_{l,l}\phi^{n,l}_h + \delta\phi^{n,l-1}_h$ into
  \eqref{eq:discrete_high_order_elliptic} and dividing by $w^i_{l,l}\neq 0$
  gives
  \begin{multline}
    \label{eq:simplified_high_order_elliptic}
    \Big(\varepsilon^2\frac{\phi^{n,l}_h -
      \frac{1}{\varepsilon^2}p(\Pi_{\mathbb{M}_h}\rho^{w,l}_h)}{a(\Pi_{\mathbb{M}_h}\rho_h^{w,l})^2}, z_h\Big)_h
    + \tau_l^2w_{l,l}^i\mathcal{L}_h\big(\Phi_h^{n,l},z_h\big)
    \\ = \tau_l \big(\mathbf{q}_h, \nabla z_h\big)
    + \big(\tilde{\rho}^{w,l}_h - \rho^{w,l}_h, z_h\big)_h.
  \end{multline}
  We expand the variables as
   \begin{alignat*}{2}
     \Phi_h &= \frac{1}{\varepsilon^2}\Phi_{0,h}  + \frac{1}{\varepsilon}\Phi_{1,h} + \Phi_{2,h},\quad
     &&\phi_h = \frac{1}{\varepsilon^2}\phi_{0,h}  + \frac{1}{\varepsilon}\phi_{1,h} + \phi_{2,h}, \\
     \mathbf{q}_h &= \mathbf{q}_{0,h} + \varepsilon\mathbf{q}_{1,h}
     +\varepsilon^2\mathbf{q}_{2,h},\quad
     &&\rho_h = \rho_{0,h} + \varepsilon \rho_{1,h} + \varepsilon^2 \rho_{2,h}.
    \end{alignat*}
  Substituting these expansions into
  \eqref{eq:simplified_high_order_elliptic} and grouping powers of
  $\varepsilon$ gives
  \begin{equation}
    \mathcal{L}_h\big(\Phi_{0,h}^{n,l}, z_h\big) = 0, \quad
    \mathcal{L}_h\big(\Phi_{1,h}^{n,l}, z_h\big) = 0
    \quad\forall z_h\in M_h.
  \end{equation}
  Testing with $z_h = \Phi_{0,h}^{n,l}$ shows
  $(\nabla\Phi_{0,h}^{n,l},\boldsymbol{\chi}_i)_{K_i} = \mathbf{0}$ for all
  $i\in\mathcal{V}_X$, and likewise for $\Phi_{1,h}^{n,l}$; hence neither
  enters the momentum update \eqref{eq:correction_update_discrete}. Since
  $\delta\phi_{0,h}^{n,l-1}$ (previous stages) is constant and
  $\phi_{0,h}^{n,l} = (\Phi_{0,h}^{n,l} -
  \delta\phi_{0,h}^{n,l-1})/w^i_{l,l}$, also
  $(\nabla\phi_{0,h}^{n,l},\boldsymbol{\chi}_i)_{K_i} = \mathbf{0}$ for all
  $i\in\mathcal{V}_X$. Thus, the $\mathcal{O}(\varepsilon^0)$ equation
  reads
  \begin{equation}
    \label{eq:order_unity_elliptic_equation}
    \Big(\frac{\phi^{n,l}_{0,h} -
      p(\Pi_{\mathbb{M}_h}\rho^{w,l}_{0,h})}{a(\Pi_{\mathbb{M}_h}\rho_{0,h}^{w,l})^2}, z_h\Big)_h
    + \tau_l^2w_{l,l}^i\mathcal{L}_h\big(\Phi_{2,h}^{n,l},z_h\big)
    =
     \tau_l \big(\mathbf{q}_{0,h}, \nabla z_h\big).
  \end{equation}
  Here, the last term of
  \eqref{eq:simplified_high_order_elliptic} vanishes, since
  \begin{equation*}
    \big(\tilde{\rho}^{w,l}_{0,h}-\rho^{w,l}_{0,h}, z_h\big)_h
    \stackrel{\eqref{eq:discrete_removal}}{=}
    \tau_l\big(\mathrm{div}_h\bbm^{n,l'}_{0,h}, z_h\big)_h
    \stackrel{\eqref{eq:cij_weak_divergence}}{=}
    -\tau_l\big(\bbm^{n,l'}_{0,h},\nabla z_h\big) = 0.
  \end{equation*}
  The last step uses that $\bbm^{n,l'}_{0,h}$ is weakly incompressible.
  Recall $\Pi_{\mathbb{M}_h}\rho^{w,l}_{0,h} = \rho^{\ast}_h$ and test
  \eqref{eq:order_unity_elliptic_equation} with $z_h :=
  \phi^{n,l}_{0,h} - p(\rho^{\ast}_h)$. Then
  $(\nabla z_h,\boldsymbol{\chi}_i)_{K_i} = \mathbf{0}$ for all $i$, hence
  $\mathcal{L}_h(\Phi^{n,l}_{2,h},z_h) = 0$ and $(\mathbf{q}_{0,h},\nabla
  z_h) = \sum_{i}\mathbf{q}_{0,i}\cdot(\boldsymbol{\chi}_i,\nabla
  z_h)_{K_i} = 0$, so that
  \begin{equation*}
    \Big(\frac{(\phi^{n,l}_{0,h} - p(\rho^{\ast}_h))^2}{a(\rho^{\ast}_h)^2},
    1\Big)_h = 0.
  \end{equation*}
  Since $m^M_k > 0$, $\phi^{n,l}_{0,h} = p(\rho^{\ast}_h)$. Since $\delta\bbm^{n,l-1}_{0,h}$ is
  weakly incompressible (by assumption, resp.\ previous stages), the
  $\mathcal{O}(\varepsilon^0)$ elliptic equation is given by the pressure equation
  \begin{equation}
     \mathcal{L}_h\big(\Phi_{2,h}^{n,l},z_h\big)
    = \frac{1}{\tau_l}\big(\tilde{\bbm}^{w,l}_{0,h}, \nabla z_h\big).
  \end{equation}
  Multiplying the $\mathcal{O}(\varepsilon^0)$ momentum update
  \eqref{eq:correction_update_discrete} by
  $(\boldsymbol{\chi}_i,\nabla z_h)_{K_i}$, $z_h\in M_h$, and summing over
  $i\in\mathcal{V}_X$ shows with the definition of $\mathcal{L}_h$ that the
  updated momentum is weakly incompressible:
  \begin{equation}
    \big(\bbm_{0,h}^{n,l}, \nabla z_h\big) = \big(\tilde{\bbm}_{0,h}^{w,l}, \nabla z_h\big) - \tau_l
    \mathcal{L}_h\big(\Phi_{2,h}^{n,l},z_h\big) = 0.
  \end{equation}
  Substituting this into the density update reveals $\rho_{0,i}^{n,l} = \tilde{\rho}_{0,i}^{w,l}$ for all
  $i\in\mathcal{V}_X$. Hence the first stage is asymptotic preserving. The same argument
  applies to the stages $l = 3,\ldots,s$;
  here $\tilde{\rho}^{w,l}_{0,h} = \rho^{n,l'}_{0,h} = \rho^{\ast}_h$,
  since the density components of the graph viscosity and of the
  high-order correction vanish for constant leading-order density, and
  $\Pi_{\mathbb{M}_h}\rho^{w,l}_{0,h} = \rho^{\ast}_h$ as
  for $l=2$, since $\bbm^{n,l'}_{0,h}$ is weakly
  incompressible.
  We note that the introduction of a graph viscosity
  \eqref{eq:update_discrete_stabilized} does not change this: $C_i\to\infty$ as $\varepsilon\to0$,
  hence
  $d^{(\mathrm{P})}_{ij} = 0$ for $\varepsilon$ sufficiently small.
  Since the IMEX scheme is GSA, stage $s+1$ is omitted and $\mathbf{U}_h^{n+1} = \mathbf{U}^{n,s}_h$, so the
  statement carries over to $\mathbf{U}^{n+1}_h$.
\end{proof}
\begin{remark}[Anelastic constraint]
  The correction step constrains the momentum, not the velocity.
  Multiplying the momentum update \eqref{eq:correction_update_discrete} by
  $(\boldsymbol{\chi}_i,\nabla z_h)_{K_i}$ and summing over
  $i\in\mathcal{V}_X$ gives on any mesh and for any $\varepsilon$
  \begin{equation*}
    \big(\bbm^{n,l}_h,\nabla z_h\big)
    = \big(\tilde{\bbm}^{w,l}_h,\nabla z_h\big)
    - \tau_l\,\mathcal{L}_h\big(\Phi^{n,l}_h,z_h\big)
    \quad\forall z_h\in M_h.
  \end{equation*}
  In the limit $\varepsilon\to0$, Proposition~\ref{prop:asymptotic_preservation}
  thus yields $(\bbm^{n,l}_{0,h},\nabla z_h) = 0$, a weak form of the
  more general anelastic constraint $\nabla\cdot\bbm_0 = 0$
  \citep{ogura_phillips_1962, klein_sound-proof_2009,
  artiano_anelastic_2026}.
\end{remark}

\begin{remark}[Consistency]
	We give a short justification why we expect second-order
	consistency of the scheme. Let $\varepsilon \geq 0$ be fixed. Assume the IMEX scheme is order $p$ and assume a uniform cartesian mesh. Let $\mathbf{U}$ be a
	smooth solution to \eqref{eq:nondimensional_euler}. Let the $\mathbf{U}_h(\bx,t^n) = \sum_{j\in\mathcal{V}_X}\mathbf{U}_j^{n}\chi_j(x)$ be projection of $\mathbf{U}$ onto $X_h$ at time $t^n$. Since $\mathbf{U}$ is smooth, $l_{ij} = 1$ for all $i,j \in\mathcal{V}_X$.
	Hence, owing to the construction of the butcher tableaus and the techniques employed for the hyperbolic prediction, $\widetilde{\mathbf{W}}^{n+1}_h$ is formally p-th order consistent in time and second order consistent in space with the system
	\begin{align*}
		\begin{cases}
			\begin{aligned}
				\partial_t \rho &= 0, \\[.5em]
				\partial_t\bbm + \nabla\cdot\big(\frac{1}{\rho}\bbm\otimes\bbm\big) &= 0,
			\end{aligned}
		\end{cases}
	\end{align*}
	see \citep{ERN_GUERMOND_II, kronbichler2025,guermond_correction_2013}.
	In addition,
	standard techniques for computing consistency errors using Taylor expansions show that the
	momentum correction step is also formally second order consistent in space and p-th order
	consistent in time with the system
	\begin{equation*}
		\partial_t\bbm +\nabla (\frac{1}{\varepsilon^2}p) = 0.
	\end{equation*}
	The density correction is more involved; however, we observe the correct convergence rates in our
	numerical tests.
\end{remark}


\section{Numerical Results}
\label{sec:numerical_results}
The scheme is implemented in ryujin \citep{Maier2021}, \citep{Guermond2022},
which is based on deal.II \citep{dealii2019design},
\citep{2025:arndt.bangerth.ea:deal}. The
Butcher tableaus of the IMEX schemes are given in
Table~\ref{tab:IMEX_schemes_butcher}. Parameter files for all tests are
available in the ryujin repository under
\texttt{prm/reproducibility/euler\_barotropic\_all\_mach}.
\begin{table}[t]
  \centering\footnotesize
  \setlength{\tabcolsep}{3pt}
  \renewcommand{\arraystretch}{1.4}
  \begin{tabular}{@{}c@{\hspace{1.5em}}c@{\hspace{1.5em}}c@{}}
    $\overbrace{\begin{tabular}[t]{c|cc}
      $0$ & $0$ & \\[.1em]
      $1$ & $1$ & $0$ \\[.1em] \hline
      & $1$ & $0$
    \end{tabular}\quad
    \begin{tabular}[t]{c|cc}
      $0$ & $0$ & \\[.1em]
      $1$ & $0$ & $1$ \\[.1em] \hline
      & $0$ & $1$
    \end{tabular}}^{\mbox{\footnotesize IMEX(1,1)}}$
    &
    $\overbrace{\begin{tabular}[t]{c|ccc}
      $0$ & $0$ & & \\[.1em]
      $\frac13$ & $\frac13$ & $0$ & \\[.1em]
      $\frac23$ & $0$ & $\frac23$ & $0$ \\[.1em] \hline
      & $\frac14$ & $0$ & $\frac34$
    \end{tabular}\quad
    \begin{tabular}[t]{c|ccc}
      $0$ & $0$ & & \\[.1em]
      $\frac13$ & $\frac13-\gamma$ & $\gamma$ & \\[.1em]
      $\frac23$ & $\gamma$ & $\frac23-2\gamma$ & $\gamma$ \\[.1em] \hline
      & $\frac14$ & $0$ & $\frac34$
    \end{tabular}}^{\mbox{\footnotesize IMEX(3,3)}}$
    &
    $\overbrace{\begin{tabular}[t]{c|ccc}
      $0$ & $0$ & & \\[.1em]
      $\mu$ & $\mu$ & $0$ & \\[.1em]
      $1$ & $\delta$ & $1-\delta$ & $0$ \\[.1em] \hline
      & $\delta$ & $1-\delta$ & $0$
    \end{tabular}\quad
    \begin{tabular}[t]{c|ccc}
      $0$ & $0$ & & \\[.1em]
      $\mu$ & $0$ & $\mu$ & \\[.1em]
      $1$ & $0$ & $1-\mu$ & $\mu$ \\[.1em] \hline
      & $0$ & $1-\mu$ & $\mu$
    \end{tabular}}^{\mbox{\footnotesize GSA-IMEX(2,2)}}$
  \end{tabular}
  \caption{Butcher tableaus (explicit left, implicit right) of the IMEX
  schemes used in Section~\ref{sec:numerical_results} with $\mu =
  1-\frac{\sqrt2}{2}$, $\delta = 1-\frac{1}{2\mu}$ and $\gamma =
  \frac12+\frac{\sqrt3}{6}$.}
  \label{tab:IMEX_schemes_butcher}
\end{table}
The prediction step uses the spatial discretization of
\citep{kronbichler2025}. The correction step uses the matrix-free operators of
deal.II with a geometric multigrid preconditioner and a Chebyshev smoother.
In all tests the time step $\tau$ is chosen with the CFL condition
introduced in Section~\ref{subsec:assumptions_hyperbolic_solver}.

\subsection{Isentropic vortex}
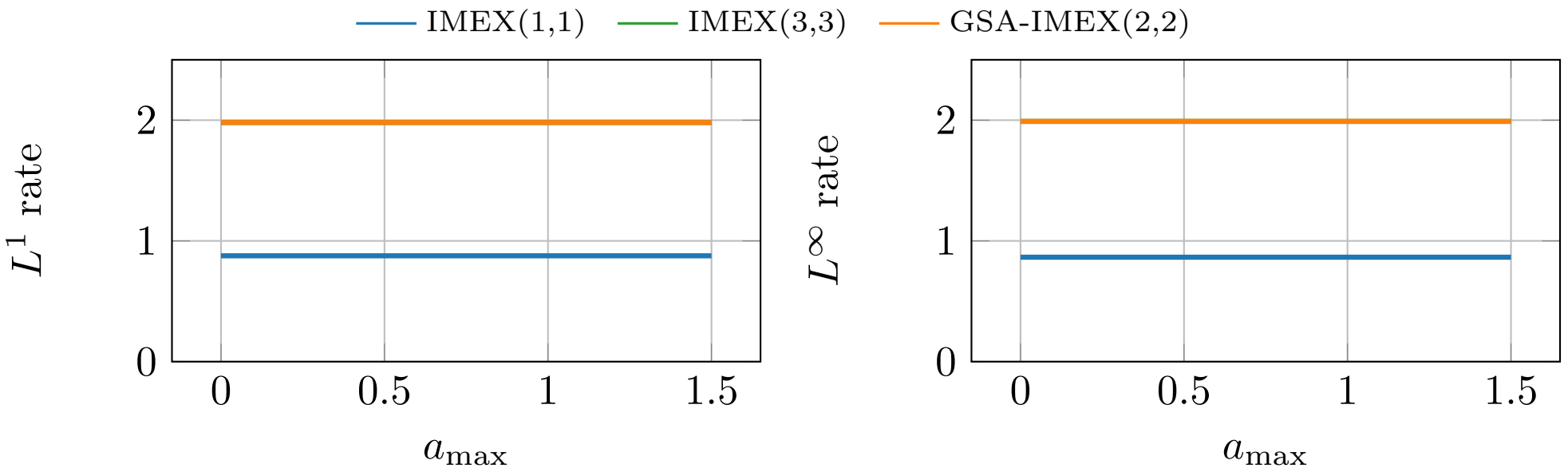
\begin{figure}[t]
  \centering
  \schemelegend{}

  \begin{subfigure}[b]{0.49\textwidth}
    \centering
    \begin{tikzpicture}
      \begin{axis}[
        scale only axis, width=\dimexpr\linewidth-1.5cm\relax, height=2.5cm,
        every axis plot post/.append style={very thick},
        ylabel={$L^{1}$ rate},
        xlabel={$a_{\max}$},
        ymin=0, ymax=2.5,
        grid=major,
        ]
        \schemecurves{vortex_rates}{x=a_max, y=L1}
      \end{axis}
    \end{tikzpicture}
    \caption{$L^{1}$}
    \label{fig:L1_rates_vs_a_max}
  \end{subfigure}
  \hfill
  \begin{subfigure}[b]{0.49\textwidth}
    \centering
    \begin{tikzpicture}
      \begin{axis}[
        scale only axis, width=\dimexpr\linewidth-1.5cm\relax, height=2.5cm,
        every axis plot post/.append style={very thick},
        ylabel={$L^{\infty}$ rate},
        xlabel={$a_{\max}$},
        ymin=0, ymax=2.5,
        grid=major,
        ]
        \schemecurves{vortex_rates}{x=a_max, y=Linf}
      \end{axis}
    \end{tikzpicture}
    \caption{$L^{\infty}$}
    \label{fig:Linf_rates_vs_a_max}
  \end{subfigure}
  \caption{Isentropic vortex: convergence rates between the two finest meshes
  of the composite error as a function of $a_{\max}$ for IMEX(1,1) with
  the first-order graph viscosity and IMEX(3,3), GSA-IMEX(2,2) with the
  limited high-order discretization; dG $\mathbb{Q}^1$.}
  \label{fig:ho_convergence_rates_vs_a_max}
\end{figure}

We first verify convergence rates with the isentropic vortex
\citep{yee_low_dissipative_1999}. It solves both the fully compressible
($\varepsilon = 1$) and the incompressible equations, so it is a solution
for any pressure cutoff $a_{\max}$. We take $p(\rho) = \rho^{\gamma}$, $\gamma = 1.4$,
vortex strength $\beta = 5$, and free stream state $\rho_{\infty} = 1$,
$\bv_{\infty} = (1,1)$ on $\Omega = [-10,10]^2$, until $T = 1$ with $\mathrm{CFL} =
.1$. We compute the composite error
\begin{equation}
  \delta_h^p = ||\rho(T) - \rho_h^N||_{L^p(\Omega)} + ||\bbm(T) - \bbm_h^N||_{L^p(\Omega)}
\end{equation}
for $p = 1,\infty$ on four meshes with $4096$, $16384$, $65536$, and
$262144$ degrees of freedom (dG) and compute the convergence rates between
the two finest meshes. We use $a_{\max}$ from 0 to 1.5 in steps of .05, the
three IMEX schemes, and dG $\mathbb{Q}^1$. For this smooth solution
the high-order flux uses no entropy-viscosity commutator (Galerkin). The rates are shown in
Figure~\ref{fig:ho_convergence_rates_vs_a_max}. IMEX(1,1) converges with
rate about $.88$ independently of $a_{\max}$. IMEX(3,3) and GSA-IMEX(2,2)
have $L^1$ and $L^\infty$ rates of about $1.98$ for all
$a_{\max}$; they converge with second order independently of the cutoff.

\subsection{Compressible Riemann problem}
\begin{figure}[t]
  \centering
  \schemelegend{\referencelegend}

  \begin{subfigure}[b]{0.49\textwidth}
    \centering
    \begin{tikzpicture}
      \begin{axis}[
        scale only axis, width=\dimexpr\linewidth-1.5cm\relax, height=4cm,
        xlabel={$x$},
        ylabel={$\rho$},
        grid=major,
        ]
        \addplot[reference] table[x=x, y=rho] {riemann_reference.txt};
        \schemecurves{riemann}{x=x, y=rho}
      \end{axis}
    \end{tikzpicture}
    \caption{$\rho$}
    \label{fig:riemann_problem_density}
  \end{subfigure}
  \hfill
  \begin{subfigure}[b]{0.49\textwidth}
    \centering
    \begin{tikzpicture}
      \begin{axis}[
        scale only axis, width=\dimexpr\linewidth-1.5cm\relax, height=4cm,
        xlabel={$x$},
        ylabel={$m$},
        grid=major,
        ]
        \addplot[reference] table[x=x, y=m] {riemann_reference.txt};
        \schemecurves{riemann}{x=x, y=m}
      \end{axis}
    \end{tikzpicture}
    \caption{$m$}
    \label{fig:riemann_problem_m}
  \end{subfigure}
  \caption{Compressible Riemann problem at the final time
  $T = .1$ with 200 cells, dG $\mathbb{Q}^1$; fully explicit reference
  with dG $\mathbb{Q}^1$ and 10000 cells.}
  \label{fig:riemann_problem_no_cutoff}
\end{figure}
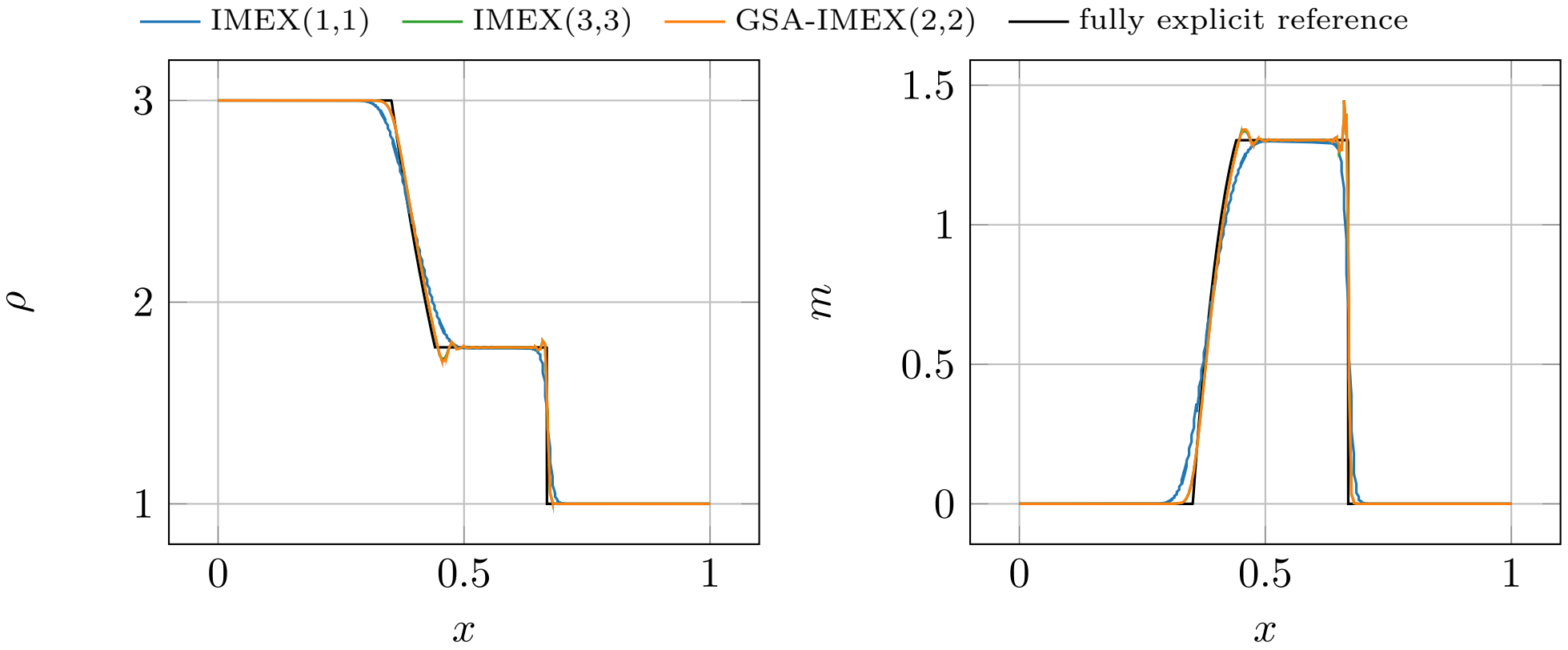

Next we verify that the scheme captures shocks and rarefactions in
the compressible regime $\varepsilon = 1$. We consider the Riemann problem
from \citep{haack_all-speed_2012} on $\Omega = [0,1]$ with $p(\rho) =
\rho^{\gamma}$, $\gamma = 1.4$, and
\begin{equation}
  \rho(x,0) = 3 \text{ for } x < .5, \quad
  \rho(x,0) = 1 \text{ for } x \geq .5, \quad
  m(x,0) = 0.
\end{equation}
We take $\tilde{p} = p$ (no sound speed cutoff), 200 cells, $T = .1$, and
$\mathrm{CFL} = .45$. The density is limited after the prediction step with an
entropy-viscosity commutator. Figure~\ref{fig:riemann_problem_no_cutoff}
shows the results and a fully explicit reference solution computed  with
$20000$ degrees of freedom. All three schemes are in good agreement with the
reference solution.
\subsection{2-D Riemann Problem}
We perform another test in the compressible regime by solving a 2-D Riemann problem introduced
in \citep{haack_all-speed_2012}. Take $\Omega = [0,1]^2$ and $\varepsilon = 1$. The initial state
is given by
\begin{equation*}
	(\rho(\bx, 0), \bbm(\bx,0)) = \begin{cases}
		(.5323, 1.206, 0)  & x < 1/2, y\geq 1/2\\
		(0.138,1.206,1.206) & x< 1/2, y < 1/2\\
		(1.5, 0, 0) & x \geq 1/2, y\geq 1/2\\
		(0.5323, 0, 1.206)  & x \geq1/2, y <1/2
	\end{cases}
\end{equation*}
with $p(\rho) = \rho^{\gamma}$ and $\gamma = 1.4$. We take $200\times200$ cells and a final
time $T = .2$ with CFL=.45. The sound speed cutoff $a_{\max}$ is chosen so that no cutoff is
performed. A reference solution is computed with $400\times 400$ cells with the fully explicit
scheme of \citep{kronbichler2025}. The intial data results in four interacting shocks. The results for the density are shown in Figure~\ref{fig:2_d_riemann}. All three schemes capture the correct shock speeds while GSA-IMEX(2,2) and IMEX(3,3) do a much better job resolving the shock interaction.
\begin{figure}[t]
	\centering
	\includegraphics[scale=.5]{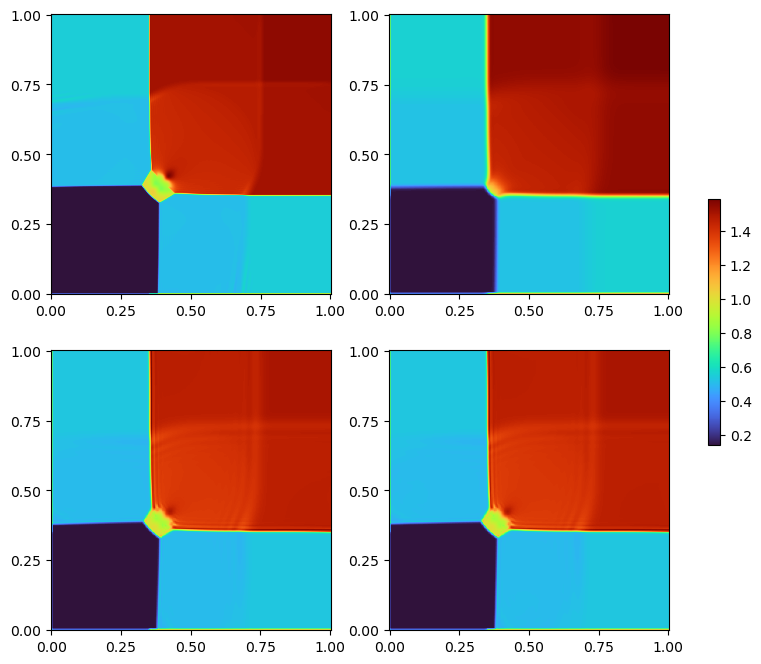}
	\caption{2-D Riemann problem, $200\times 200$ cells, dG $\mathbb{Q}^1$, $\varepsilon = 1$.
		density $\rho$. The group of plots is
		organized in the following way: top left: reference solution, top right: IMEX(1,1), bottom left:
		GSA-IMEX(2,2), bottom right: IMEX(3,3).}
	\label{fig:2_d_riemann}
\end{figure}
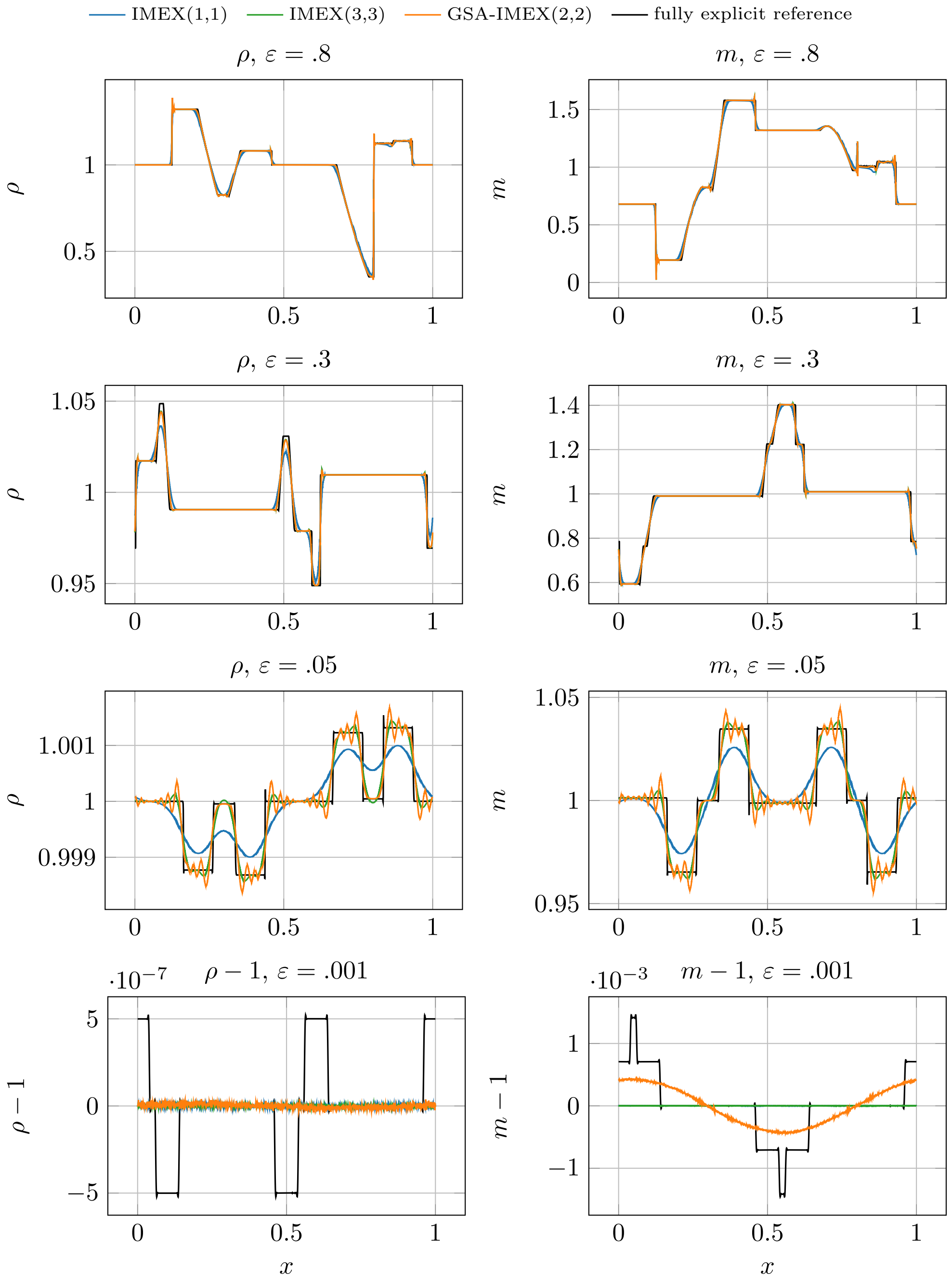
\begin{figure}[p]
  \centering
  \newlength{\degondwidth}\setlength{\degondwidth}{\dimexpr0.5\textwidth-1.6cm\relax}
  \schemelegend{\referencelegend}

  \begin{tikzpicture}
    \begin{axis}[
      scale only axis, width=\degondwidth, height=3.0cm,
      title={$\rho$, $\varepsilon=.8$}, title style={yshift=-1ex},
      ylabel={$\rho$},
      grid=major,
      yticklabel style={/pgf/number format/.cd, fixed, precision=3},
      ]
      \IfFileExists{degond_eps0.8_reference.txt}{\addplot[reference] table[x=x, y=rho] {degond_eps0.8_reference.txt};}{}
      \schemecurves{degond_eps0.8}{x=x, y=rho}
    \end{axis}
  \end{tikzpicture}
  \hfill
  \begin{tikzpicture}
    \begin{axis}[
      scale only axis, width=\degondwidth, height=3.0cm,
      title={$m$, $\varepsilon=.8$}, title style={yshift=-1ex},
      ylabel={$m$},
      grid=major,
      yticklabel style={/pgf/number format/.cd, fixed, precision=3},
      ]
      \IfFileExists{degond_eps0.8_reference.txt}{\addplot[reference] table[x=x, y=m] {degond_eps0.8_reference.txt};}{}
      \schemecurves{degond_eps0.8}{x=x, y=m}
    \end{axis}
  \end{tikzpicture}

  \vspace{0.1cm}
  \begin{tikzpicture}
    \begin{axis}[
      scale only axis, width=\degondwidth, height=3.0cm,
      title={$\rho$, $\varepsilon=.3$}, title style={yshift=-1ex},
      ylabel={$\rho$},
      grid=major,
      yticklabel style={/pgf/number format/.cd, fixed, precision=3},
      ]
      \IfFileExists{degond_eps0.3_reference.txt}{\addplot[reference] table[x=x, y=rho] {degond_eps0.3_reference.txt};}{}
      \schemecurves{degond_eps0.3}{x=x, y=rho}
    \end{axis}
  \end{tikzpicture}
  \hfill
  \begin{tikzpicture}
    \begin{axis}[
      scale only axis, width=\degondwidth, height=3.0cm,
      title={$m$, $\varepsilon=.3$}, title style={yshift=-1ex},
      ylabel={$m$},
      grid=major,
      yticklabel style={/pgf/number format/.cd, fixed, precision=3},
      ]
      \IfFileExists{degond_eps0.3_reference.txt}{\addplot[reference] table[x=x, y=m] {degond_eps0.3_reference.txt};}{}
      \schemecurves{degond_eps0.3}{x=x, y=m}
    \end{axis}
  \end{tikzpicture}

  \vspace{0.1cm}
  \begin{tikzpicture}
    \begin{axis}[
      scale only axis, width=\degondwidth, height=3.0cm,
      title={$\rho$, $\varepsilon=.05$}, title style={yshift=-1ex},
      ylabel={$\rho$},
      grid=major,
      yticklabel style={/pgf/number format/.cd, fixed, precision=3},
      ]
      \IfFileExists{degond_eps0.05_reference.txt}{\addplot[reference] table[x=x, y=rho] {degond_eps0.05_reference.txt};}{}
      \schemecurves{degond_eps0.05}{x=x, y=rho}
    \end{axis}
  \end{tikzpicture}
  \hfill
  \begin{tikzpicture}
    \begin{axis}[
      scale only axis, width=\degondwidth, height=3.0cm,
      title={$m$, $\varepsilon=.05$}, title style={yshift=-1ex},
      ylabel={$m$},
      grid=major,
      yticklabel style={/pgf/number format/.cd, fixed, precision=3},
      ]
      \IfFileExists{degond_eps0.05_reference.txt}{\addplot[reference] table[x=x, y=m] {degond_eps0.05_reference.txt};}{}
      \schemecurves{degond_eps0.05}{x=x, y=m}
    \end{axis}
  \end{tikzpicture}

  \vspace{0.1cm}
  \begin{tikzpicture}
    \begin{axis}[
      scale only axis, width=\degondwidth, height=3.0cm,
      title={$\rho-1$, $\varepsilon=.001$}, title style={yshift=-1ex},
      xlabel={$x$}, ylabel={$\rho-1$},
      grid=major,
      ]
      \IfFileExists{degond_eps0.001_reference.txt}{\addplot[reference] table[x=x, y=drho] {degond_eps0.001_reference.txt};}{}
      \schemecurves{degond_eps0.001}{x=x, y=drho}
    \end{axis}
  \end{tikzpicture}
  \hfill
  \begin{tikzpicture}
    \begin{axis}[
      scale only axis, width=\degondwidth, height=3.0cm,
      title={$m-1$, $\varepsilon=.001$}, title style={yshift=-1ex},
      xlabel={$x$}, ylabel={$m-1$},
      grid=major,
      ]
      \IfFileExists{degond_eps0.001_reference.txt}{\addplot[reference] table[x=x, y=dm] {degond_eps0.001_reference.txt};}{}
      \schemecurves{degond_eps0.001}{x=x, y=dm}
    \end{axis}
  \end{tikzpicture}

  \caption{Riemann problem of Degond and Tang: density
  (left) and momentum (right) at the final time $T=.05$ for $\varepsilon =
  .8, .3, .05, .001$ (top to bottom; for $\varepsilon = .001$ the
  deviations $\rho-1$ and $m-1$), 1000 cells, dG $\mathbb{Q}^1$, and the
  fully explicit reference with cG $\mathbb{Q}^1$ and 10000 cells.}
  \label{fig:degond_solution_grid}
\end{figure}
\subsection{Riemann problem of Degond and Tang}
Next we verify that the scheme remains stable and accurate from the
compressible to the low Mach regime, with a time step independent of
$\varepsilon$. We consider the Riemann problem of \citep{degond_all_2011} on $\Omega = [0,1]$
with $p(\rho) = \rho^2$ and
\begin{equation}
  \rho(x, 0) = \begin{cases}
    1             & \text{ if } x\in [0,.2]\\
    1 + \varepsilon^2 & \text{ if } x\in [.2,.3]\\
    1              &\text{ if } x\in [.3,.7]\\
    1 - \varepsilon^2   &\text{ if } x\in [.7,.8]\\
    1             &\text{ if } x\in [.8,1]
  \end{cases}, \;
  m(x,0) = \begin{cases}
    1 - \varepsilon^2/2  &\text{ if }  x\in [0,.2]\\
    1                 &\text{ if } x\in [.2,.3]\\
    1 + \varepsilon^2/2  &\text{ if } x\in [.3,.7]\\
    1                &\text{ if } x\in [.7,.8]\\
    1 - \varepsilon^2/2    &\text{ if } x\in [.8,1]
  \end{cases}
\end{equation}
We take $a_{\max} = 1.5$ (corresponding to $\alpha = 1$ in
\citep{degond_all_2011}), 1000 cells, $T = .05$, $\mathrm{CFL} = .45$, and
$\varepsilon = .8, .3, .05, .001$. The reference solution is computed
with the fully explicit scheme of \citep{kronbichler2025} with 10000 cells.
The results are shown in Figure~\ref{fig:degond_solution_grid}.
For $\varepsilon = .8, .3, .05$ all three schemes agree well with the
reference solution, and IMEX(3,3) and GSA-IMEX(2,2) resolve the waves more
sharply than IMEX(1,1); for $\varepsilon = .001$ the time step does not
resolve the acoustic waves, which IMEX(1,1) and IMEX(3,3) damp almost
completely and GSA-IMEX(2,2) damps to about a third of their amplitude.

For $\varepsilon = 10^{-k}$, $k = 1,2,3,4$, 200 cells, and $\mathrm{CFL} = .45$,
Table~\ref{tab:time_step_comparison} lists the initial time step $\tau$ of
IMEX(1,1) with $a_{\max} = 1.5$ and dG $\mathbb{Q}^1$, and the time step
$\tau_{ref}$ of the forward Euler method of the fully explicit solver.
The time step $\tau$ does not degrade as $\varepsilon \to 0$, whereas
$\tau_{ref}$ decreases proportionally to $\varepsilon$.
\begin{table}[t]
  \centering
  \begin{tabular}{cccc}
    \toprule
    \boldmath$\varepsilon$ & \boldmath$\tau_{ref}$ & \boldmath$\tau$
    & \boldmath$\tau/\tau_{ref}$ \\[0.25em]
    $10^{-1}$ & 3.70e-5 & 2.33e-4 & 6.30 \\
    $10^{-2}$ & 3.95e-6 & 2.33e-4 & 58.99 \\
    $10^{-3}$ & 3.97e-7 & 2.33e-4 & 587 \\
    $10^{-4}$ & 3.98e-8 & 2.33e-4 & 5854 \\
    \bottomrule
  \end{tabular}
  \caption{Initial time steps of IMEX(1,1) with $a_{\max} = 1.5$ and dG
  $\mathbb{Q}^1$, and of the fully explicit method.}
  \label{tab:time_step_comparison}
\end{table}
  %
\subsection{Acoustic pulse crossing a Gresho vortex}
\begin{table}[t]
  \centering\footnotesize\setlength{\tabcolsep}{4pt}
  \begin{filecontents*}{acoustic_vortex_dg.txt}
eps	amax	scheme	e_omega_1	amplitude_1	e_omega_10	amplitude_10
0.1	1.5	imex11	2.659e-01	7.183e-01	6.040e-01	2.189e-01
0.1	1.5	imex33	6.409e-02	1.125e+00	1.922e-01	4.960e-01
0.1	1.5	gsaimex22	2.165e-01	1.059e+00	4.697e-01	4.637e-01
0.01	1.5	imex11	1.084e-01	2.973e-01	2.632e-01	1.382e-02
0.01	1.5	imex33	3.354e-02	6.201e-01	8.798e-02	3.054e-01
0.01	1.5	gsaimex22	2.701e-02	9.654e-01	8.914e-02	7.188e-01
0.01	15	imex11	2.239e-01	6.249e-01	5.070e-01	1.706e-01
0.01	15	imex33	5.139e-02	9.772e-01	9.552e-02	8.691e-01
0.01	15	gsaimex22	4.734e-02	1.001e+00	1.020e-01	1.101e+00
0.001	1.5	imex11	3.392e-02	3.311e-02	1.075e-01	5.930e-05
0.001	1.5	imex33	2.458e-02	2.643e-01	6.395e-02	5.066e-03
0.001	1.5	gsaimex22	3.348e-02	3.353e-01	1.071e-01	1.845e-01
\end{filecontents*}
\pgfplotstabletypeset[
    columns={eps,amax,scheme,e_omega_1,amplitude_1,e_omega_10,amplitude_10},
    every head row/.style={before row=\toprule, after row={\noalign{\vspace{0.25em}}}},
    every last row/.style={after row=\bottomrule},
    every row no 2/.style={after row={\noalign{\vspace{0.25em}}}},
    every row no 5/.style={after row={\noalign{\vspace{0.25em}}}},
    every row no 8/.style={after row={\noalign{\vspace{0.25em}}}},
    columns/eps/.style={string type, column name={\boldmath$\varepsilon$}},
    columns/amax/.style={string type, column name={\boldmath$a_{\max}$}},
    columns/scheme/.style={string type, column name={}, column type=l,
      string replace={imex11}{IMEX(1,1)}, string replace={gsaimex22}{GSA-IMEX(2,2)},
      string replace={imex33}{IMEX(3,3)}},
    columns/e_omega_1/.style={column name={\boldmath$e_\omega^{(1)}$}, sci, sci zerofill, precision=1},
    columns/amplitude_1/.style={column name={\boldmath$a^{(1)}/a_0$}, fixed, fixed zerofill, precision=3},
    columns/e_omega_10/.style={column name={\boldmath$e_\omega^{(10)}$}, sci, sci zerofill, precision=1},
    columns/amplitude_10/.style={column name={\boldmath$a^{(10)}/a_0$}, sci, sci zerofill, precision=1},
    ]{acoustic_vortex_dg.txt}
  \caption{Acoustic pulse crossing a Gresho vortex:
  relative $\ell^2$ error $e_\omega^{(k)}$ of the vorticity and retained
  pulse amplitude $a^{(k)}/a_0$ after $k = 1$ and $k = 10$ acoustic
  periods, $256\times128$ cells, dG $\mathbb{Q}^1$, for the cutoff
  $a_{\max} = 1.5$ and, for $\varepsilon = .01$, the intermediate cutoff
  $a_{\max} = 15$.}
  \label{tab:acoustic_vortex}
\end{table}
\begin{figure}[t]
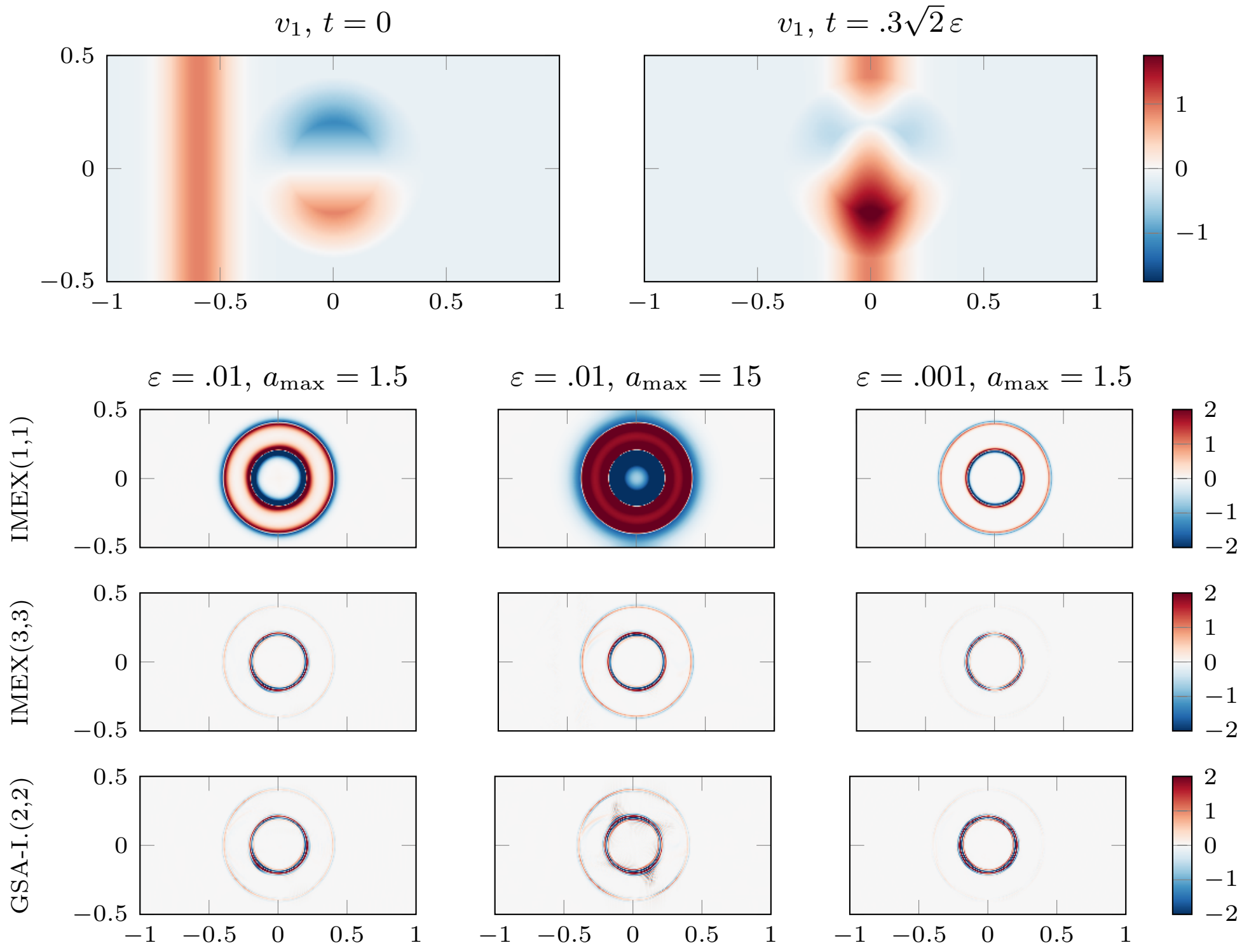

  \centering
  \def\pf{acoustic_snapshot}
  \setlength{\snapshotwidth}{\dimexpr0.5\textwidth-1.8cm\relax}
  \noindent\makebox[\linewidth]{%
  \snapshot{\pf_v1_t0.png}{$v_1$, $t = 0$}{1.75}{}\hspace{.4cm}%
  \snapshot{\pf_v1_t0.3.png}{$v_1$, $t = .3\sqrt2\,\varepsilon$}{1.75}{yticklabels={}, colorbar}}

  \vspace{.3cm}
  \setlength{\snapshotwidth}{\dimexpr(\textwidth-4.4cm)/3\relax}
  \noindent\makebox[\linewidth]{%
  \snapshot{\pf_domega_imex11_dg_eps0.01.png}{$\varepsilon = .01$, $a_{\max} = 1.5$}{2}{xticklabels={}, ylabel={IMEX(1,1)}, ylabel style={font=\scriptsize}}\hfill%
  \snapshot{\pf_domega_imex11_dg_eps0.01_a15.png}{$\varepsilon = .01$, $a_{\max} = 15$}{2}{xticklabels={}, yticklabels={}}\hfill%
  \snapshot{\pf_domega_imex11_dg.png}{$\varepsilon = .001$, $a_{\max} = 1.5$}{2}{xticklabels={}, yticklabels={}, colorbar}}

  \noindent\makebox[\linewidth]{%
  \snapshot{\pf_domega_imex33_dg_eps0.01.png}{}{2}{xticklabels={}, ylabel={IMEX(3,3)}, ylabel style={font=\scriptsize}}\hfill%
  \snapshot{\pf_domega_imex33_dg_eps0.01_a15.png}{}{2}{xticklabels={}, yticklabels={}}\hfill%
  \snapshot{\pf_domega_imex33_dg.png}{}{2}{xticklabels={}, yticklabels={}, colorbar}}

  \noindent\makebox[\linewidth]{%
  \snapshot{\pf_domega_gsaimex22_dg_eps0.01.png}{}{2}{ylabel={GSA-I.(2,2)}, ylabel style={font=\scriptsize}}\hfill%
  \snapshot{\pf_domega_gsaimex22_dg_eps0.01_a15.png}{}{2}{yticklabels={}}\hfill%
  \snapshot{\pf_domega_gsaimex22_dg.png}{}{2}{yticklabels={}, colorbar}}
  \caption{Acoustic pulse crossing a Gresho vortex,
  $256\times128$ cells, dG $\mathbb{Q}^1$. Top: velocity $v_1$ at $t = 0$
  and after $.3$ acoustic periods (pulse at $x_1 = 0$), $\varepsilon =
  .01$, GSA-IMEX(2,2). Below: vorticity error $\omega_h(T) - \omega_h(0)$ after 10 acoustic periods for
  $\varepsilon = .01$ with $a_{\max} = 1.5$ (left) and $a_{\max} = 15$
  (middle), and for $\varepsilon = .001$ with $a_{\max} = 1.5$ (right); the
  exact vorticity takes values in $[-5, 10]$, the
  color scale is clipped at $\pm2$.}
  \label{fig:acoustic_vortex_snapshots}
\end{figure}
Next we test how well the scheme preserves an incompressible vortex that
is crossed by an acoustic pulse, and how strongly it damps the pulse. The
sound speed is $c(\rho) =
\sqrt{2\rho}/\varepsilon \approx \sqrt2/\varepsilon$, and the Mach number
is of order $\varepsilon$. For $a_{\max} = 1.5$ and $\varepsilon \le .1$ the
pressure cutoff is active in the whole domain. The prediction step then
advects the vortex, and the correction step carries the fast acoustic
waves. For $\varepsilon = .01$ we also consider the intermediate cutoff
$a_{\max} = 15$, where the prediction step carries a larger part of the
acoustic waves. We consider a barotropic variant of the test of
\citet{hope_collins_artificial_2023}, in which an acoustic pulse crosses a
Gresho vortex \citep{gresho_theory_1990}. Let $\Omega = [-1,1]\times[-.5,.5]$
with periodic boundary conditions, $p(\rho) = \rho^2$, and $a_{\max} = 1.5$.
The vortex is centered at the origin with the angular velocity
\begin{equation*}
  u_\varphi(r) = \begin{cases}
    5r & r < .2, \\ 2-5r & .2 \le r < .4, \\ 0 & r \ge .4,
  \end{cases}
\end{equation*}
and the density $\rho_v$ given by $\varepsilon^{-2}p(\rho_v) =
\varepsilon^{-2}p(1) + \pi(r)$, where $\pi$ is the pressure of the
incompressible Gresho vortex with $\pi(r) = 0$ for $r \ge .4$. With $g(x) =
\exp(-(x+.6)^2/(2\cdot .1^2))$, the initial data is set to
\begin{equation*}
  \rho(\bx,0) = \rho_v + \frac{g(x_1)}{c(1)}, \qquad
  \bv(\bx,0) = \bv_v + \big(g(x_1) - \bar g\big)\,\mathbf{e}_1,
\end{equation*}
with $c(1) = \sqrt2/\varepsilon$ and $\bar g = .1\sqrt{2\pi}/2$. The acoustic
period is $\sqrt2\,\varepsilon$. We use $256\times128$ cells, $\mathrm{CFL} = .45$,
$\varepsilon = .1, .01, .001$, and $T$ equal to 1 and 10 acoustic periods.
One acoustic period takes about 620, 65, and 7 time steps with IMEX(1,1)
and about 230, 23, and 3 with IMEX(3,3) for $\varepsilon = .1, .01, .001$,
respectively.
Table~\ref{tab:acoustic_vortex} lists the relative $\ell^2$ error of the
vorticity, $e_\omega = \|\omega_h(T) -
\omega_h(0)\|_{\ell^2}/\|\omega_h(0)\|_{\ell^2}$, and the retained
amplitude $a(T)/a(0)$, where $a(t) = \max_{x_1}\int_{-.5}^{.5}
v_1(\bx,t)\,\text{d}x_2$. Figure~\ref{fig:acoustic_vortex_snapshots} shows
$v_1$ and the vorticity error $\omega_h(T) - \omega_h(0)$.
For $\varepsilon = .01$ and the intermediate cutoff $a_{\max} = 15$, the
pulse retains $.87$ (IMEX(3,3)) and $1.10$ (GSA-IMEX(2,2)) of its amplitude
after 10 acoustic periods at a nearly unchanged vorticity error, $e_\omega^{(10)}
\approx .1$, with about five times as many time steps.
\subsection{Radial Implosion}
\begin{figure}[t]
	\centering
	\begin{subfigure}[b]{0.49\textwidth}
		\centering
		\includegraphics[scale=.3]{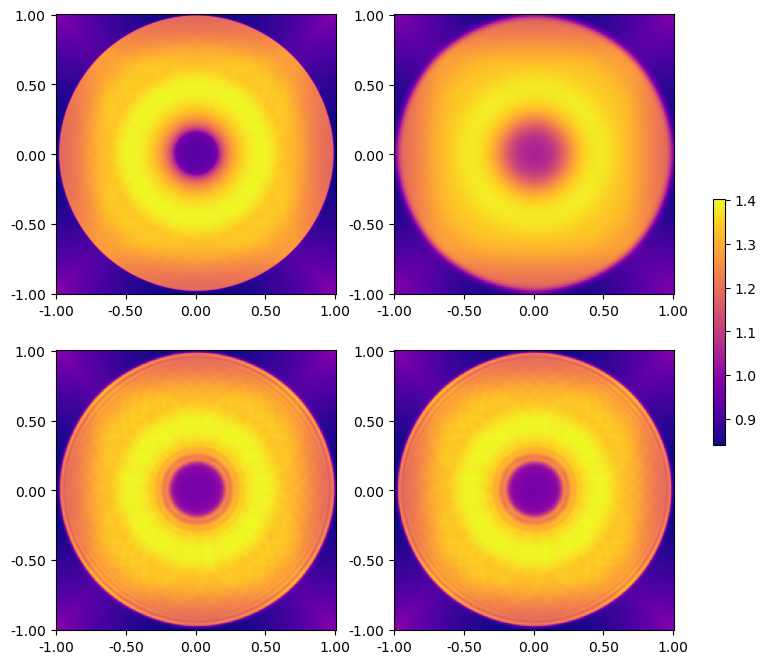}
		\caption{$\rho$, $\varepsilon = 1$}
	\end{subfigure}
	\hfill
	\begin{subfigure}[b]{0.49\textwidth}
		\centering
		\includegraphics[scale=.3]{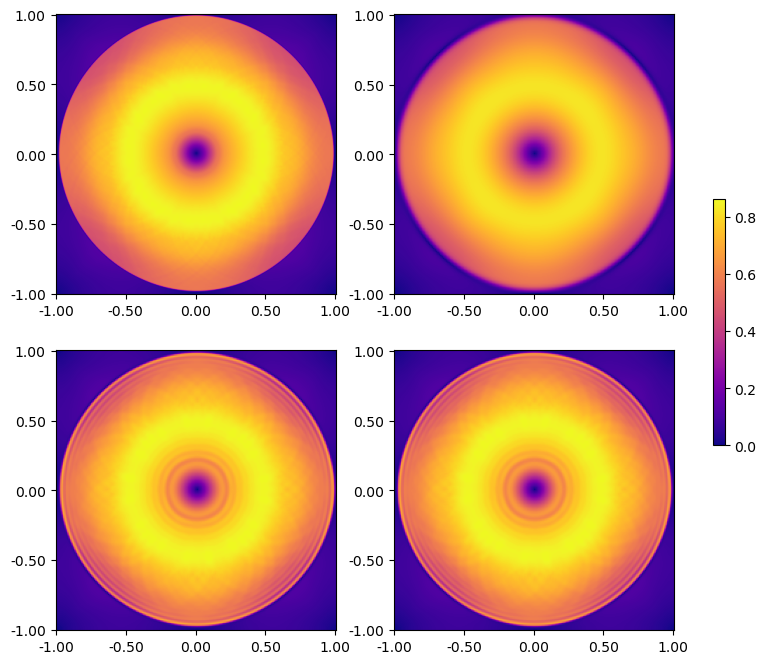}
		\caption{$||\bbm||_{\ell^2}$, $\varepsilon = 1$}
	\end{subfigure}
	\vspace{1.em}
	\begin{subfigure}[b]{0.49\textwidth}
		\centering
		\includegraphics[scale=.3]{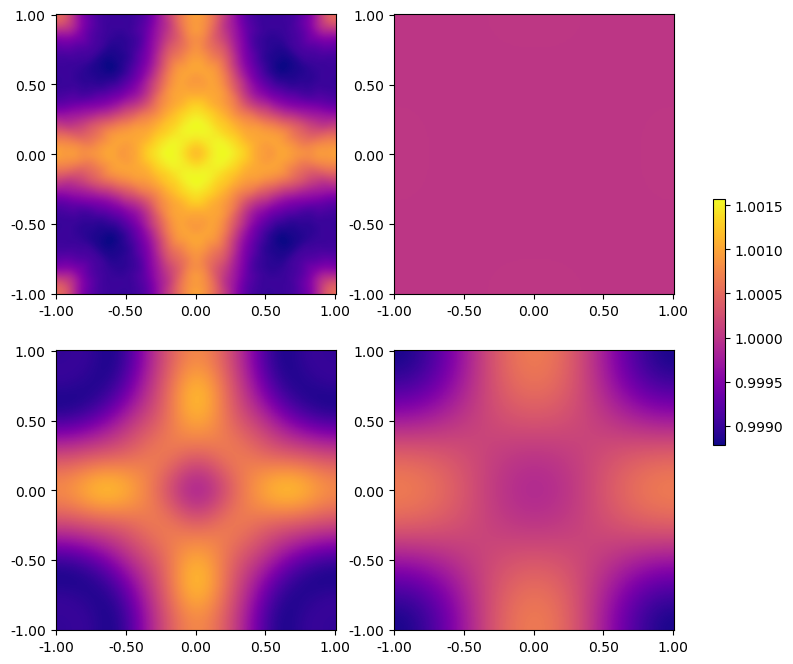}
		\caption{$\rho$, $\varepsilon = .01$}
	\end{subfigure}
	\hfill
	\begin{subfigure}[b]{0.49\textwidth}
		\centering
		\includegraphics[scale=.3]{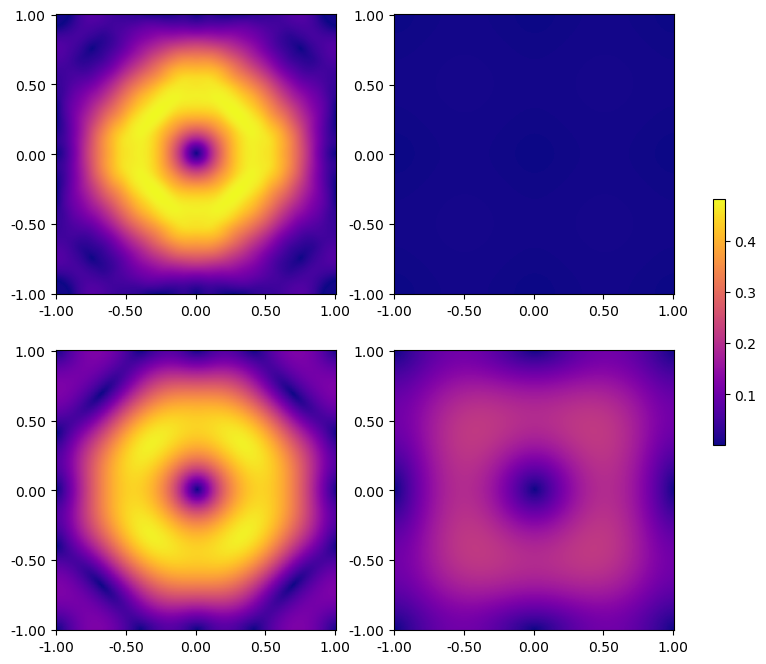}
		\caption{$||\bbm||_{\ell^2}$, $\varepsilon = .01$}
	\end{subfigure}
	\caption{Radial implosion, $200\times 200$ ($400\times 400$ for reference) cells, dG $\mathbb{Q}^1$. Left:
		density $\rho$. Right: momentum magnitude $||\bbm||_{\ell^2}$. Top row: solution for
		$\varepsilon=1$ at final time $t=.3$, bottom row: $\varepsilon=.01$ at final time $t=.1$. Each
		group of plots is organized in the following way: top left: reference solution, top right:
		IMEX(1,1), bottom left:
		GSA-IMEX(2,2), bottom right: IMEX(3,3). The color scale of the reference solution is used for
		all plots in a grouping.}
	\label{fig:radial_implosion_combined_plots}
\end{figure}

Next we compute a radial implosion as outlined in \citep{dimarco_study_2017}. Take $\Omega = [-1,1]^2$, $p(\rho) = \rho^2$, $a_{\max} = 1$ with periodic boundary conditions. We take $200$ cells in each direction for a total of $160,000$ degrees of freedom. The initial data is given by:
\begin{align*}
	\rho(\bx,0) &=
		1 + \varepsilon^2\delta_{r^2\leq 1/4}
	\\
	\bbm(\bx, 0) &=
		-\frac{1}{r}\max(0,1-r))(1-\exp(-16r^2))\begin{bmatrix}
			x\\
			y
		\end{bmatrix}\delta_{r > \text{1.e-15}}
\end{align*}
where $\delta_{r^2\leq 1/4}$ and $\delta_{r > 1.e-15} $ are indicator functions on their respective
domains. We test different time stepping methods for $\varepsilon = 1, .01$ to test both the
compressible and incompressible regimes. For $\varepsilon = 1$, we use $T = .3$ and $T = .1$ for
$\varepsilon = .01$. For both cases we use CFL = .45. Two reference solutions are computed with
the fully explicit scheme of \citep{kronbichler2025}, one with 640,000 degrees of freedom to
compare plots and another with 160,000 degrees of freedom to compare time steps. We present
the solution at the final time for time stepping methods IMEX(1,1), GSA-IMEX(2,2), and IMEX(3,3).
For $\varepsilon = 1$, all three time stepping scheme are able to reproduce the profile of the
reference solution. However, the solution computed by IMEX(1,1) is more diffusive than that of
IMEX(3,3) and GSA-IMEX(2,2). For $\varepsilon = .01$, the IMEX(1,1) solution has relaxed
signifcantly and the variations in density are on the order of $10^{-5}$. The relaxation of
GSA-IMEX(2,2) is much less significant and the solution retains the overall shape of the reference. The number of time steps needed in order to reach $t=.1$
are 248 for IMEX(1,1), 197 for GSA-IMEX(2,2), and 89 for IMEX(3,3), while the reference required
7991. Plots are shown in Figure~\ref{fig:radial_implosion_combined_plots}.

 %
\section{Conclusion}
A fully discete second-order accurate method for solving the barotropic compressible Euler
equations at all Mach numbers has been developed. The novelty of this work is the introduction of
a restricted pressure based on a maximum allowed wavespeed, a special treatment of the
hyperbolic flux in order to compute an invariant domain preserving predictor, and a graph viscosity
that restores the acoustic viscosity that is absent in the predictor when the time step resolves the
acoustics. The method is asymptotic preserving and stable under a hyperbolic CFL condition
independent of the Mach number. An array of numerical tests were performed to demonstrate the
ability of the scheme to capture correct shock speeds in the compressible regime while overstepping the acoustics at low Mach numbers. In subsequent work, the extension of the scheme
to the full compressible Euler equations will be discussed.
\clearpage
\bibliography{references}

\begin{thebibliography}{54}
\providecommand{\natexlab}[1]{#1}
\providecommand{\url}[1]{\texttt{#1}}
\expandafter\ifx\csname urlstyle\endcsname\relax
  \providecommand{\doi}[1]{doi: #1}\else
  \providecommand{\doi}{doi: \begingroup \urlstyle{rm}\Url}\fi

\bibitem[Alazard(2008)]{Thomas_Alazard_mini_course_low_mach}
T.~Alazard.
\newblock A minicourse on the low {Mach} number limit.
\newblock \emph{Discrete and Continuous Dynamical Systems - S}, 1\penalty0
  (3):\penalty0 365--404, 2008.
\newblock ISSN 1937-1632.
\newblock \doi{10.3934/dcdss.2008.1.365}.

\bibitem[Almgren et~al.(1996)Almgren, Bell, and Szymczak]{ApproxProjection}
A.~S. Almgren, J.~B. Bell, and W.~G. Szymczak.
\newblock A numerical method for the incompressible {Navier}-{Stokes} equations
  based on an approximate projection.
\newblock \emph{SIAM Journal on Scientific Computing}, 17\penalty0
  (2):\penalty0 358--369, 1996.
\newblock \doi{10.1137/S1064827593244213}.

\bibitem[Almgren et~al.(2007)Almgren, Bell, and Zingale]{Almgren_2007}
A.~S. Almgren, J.~B. Bell, and M.~Zingale.
\newblock {MAESTRO}: A low {Mach} number stellar hydrodynamics code.
\newblock \emph{Journal of Physics: Conference Series}, 78\penalty0
  (1):\penalty0 012085, jul 2007.
\newblock \doi{10.1088/1742-6596/78/1/012085}.

\bibitem[Anandan and Lukáčová-Medvid'ová(2025)]{anandan_provably_2025}
M.~Anandan and M.~Lukáčová-Medvid'ová.
\newblock Provably fully discrete energy-stable and asymptotic-preserving
  scheme for barotropic {Euler} equations, Nov. 2025.
\newblock URL \url{http://arxiv.org/abs/2511.19679}.
\newblock arXiv:2511.19679 [math.NA].

\bibitem[Arndt et~al.(2021)Arndt, Bangerth, Davydov, Heister, Heltai,
  Kronbichler, Maier, Pelteret, Turcksin, and Wells]{dealii2019design}
D.~Arndt, W.~Bangerth, D.~Davydov, T.~Heister, L.~Heltai, M.~Kronbichler,
  M.~Maier, J.-P. Pelteret, B.~Turcksin, and D.~Wells.
\newblock The {deal.II} finite element library: Design, features, and insights.
\newblock \emph{Computers \& Mathematics with Applications}, 81:\penalty0
  407--422, 2021.
\newblock ISSN 0898-1221.
\newblock \doi{10.1016/j.camwa.2020.02.022}.

\bibitem[Arndt et~al.(2025)Arndt, Bangerth, Bergbauer, Blais, Fehling,
  Gassm\"{o}ller, Heister, Heltai, Kronbichler, Maier, Munch, Scheuerman,
  Turcksin, Uzunbajakau, Wells, and Wichrowski]{2025:arndt.bangerth.ea:deal}
D.~Arndt, W.~Bangerth, M.~Bergbauer, B.~Blais, M.~Fehling, R.~Gassm\"{o}ller,
  T.~Heister, L.~Heltai, M.~Kronbichler, M.~Maier, P.~Munch, S.~Scheuerman,
  B.~Turcksin, S.~Uzunbajakau, D.~Wells, and M.~Wichrowski.
\newblock The {deal.II} library, version 9.7.
\newblock \emph{Journal of Numerical Mathematics}, 33\penalty0 (4):\penalty0
  403--415, 2025.
\newblock \doi{10.1515/jnma-2025-0115}.

\bibitem[Artiano et~al.(2026)Artiano, Ranocha, and
  Samantaray]{artiano_anelastic_2026}
M.~Artiano, H.~Ranocha, and S.~Samantaray.
\newblock Asymptotic-preserving and well-balanced linearly implicit {IMEX}
  schemes for the anelastic limit of the isentropic {Euler} equations with
  gravity.
\newblock arXiv:2604.11573, 2026.
\newblock URL \url{https://arxiv.org/abs/2604.11573}.

\bibitem[Asano(1987)]{asano_incompressible_1987}
K.~Asano.
\newblock On the incompressible limit of the compressible {Euler} equation.
\newblock \emph{Japan Journal of Applied Mathematics}, 4\penalty0 (3):\penalty0
  455--488, Oct. 1987.
\newblock ISSN 0910-2043.
\newblock \doi{10.1007/BF03167815}.

\bibitem[Bonner(2007)]{bonner_compressible_nodate}
M.~P. Bonner.
\newblock Compressible subsonic flow on a staggered grid.
\newblock Master's thesis, The University of British Columbia, 2007.

\bibitem[Boscarino et~al.(2018)Boscarino, Russo, and
  Scandurra]{boscarino_all_2018}
S.~Boscarino, G.~Russo, and L.~Scandurra.
\newblock All {Mach} {Number} {Second} {Order} {Semi}-implicit {Scheme} for the
  {Euler} {Equations} of {Gas} {Dynamics}.
\newblock \emph{Journal of Scientific Computing}, 77\penalty0 (2):\penalty0
  850--884, Nov. 2018.
\newblock ISSN 0885-7474, 1573-7691.
\newblock \doi{10.1007/s10915-018-0731-9}.

\bibitem[Boscarino et~al.(2019)Boscarino, Qiu, Russo, and
  Xiong]{boscarino_high_2019}
S.~Boscarino, J.-M. Qiu, G.~Russo, and T.~Xiong.
\newblock A high order semi-implicit {IMEX} {WENO} scheme for the all-{Mach}
  isentropic {Euler} system.
\newblock \emph{Journal of Computational Physics}, 392:\penalty0 594--618,
  Sept. 2019.
\newblock ISSN 00219991.
\newblock \doi{10.1016/j.jcp.2019.04.057}.

\bibitem[Chorin(1968)]{Chorin}
A.~J. Chorin.
\newblock Numerical solution of the {Navier}-{Stokes} equations.
\newblock \emph{Math. Comp.}, 22\penalty0 (104):\penalty0 745--762, 1968.
\newblock \doi{10.1090/S0025-5718-1968-0242392-2}.

\bibitem[Cordier et~al.(2012)Cordier, Degond, and Kumbaro]{Cordier_2012}
F.~Cordier, P.~Degond, and A.~Kumbaro.
\newblock An asymptotic-preserving all-speed scheme for the {Euler} and
  {Navier}–{Stokes} equations.
\newblock \emph{Journal of Computational Physics}, 231\penalty0 (17):\penalty0
  5685--5704, July 2012.
\newblock ISSN 0021-9991.
\newblock \doi{10.1016/j.jcp.2012.04.025}.

\bibitem[Degond and Tang(2011)]{degond_all_2011}
P.~Degond and M.~Tang.
\newblock All speed scheme for the low {Mach} number limit of the isentropic
  {Euler} equations.
\newblock \emph{Communications in Computational Physics}, 10\penalty0
  (1):\penalty0 1--31, 2011.
\newblock ISSN 1815-2406, 1991-7120.
\newblock \doi{10.4208/cicp.210709.210610a}.

\bibitem[Dellacherie(2010)]{dellacherie_analysis_2010}
S.~Dellacherie.
\newblock Analysis of {Godunov} type schemes applied to the compressible
  {Euler} system at low {Mach} number.
\newblock \emph{Journal of Computational Physics}, 229\penalty0 (4):\penalty0
  978--1016, 2010.
\newblock \doi{10.1016/j.jcp.2009.09.044}.

\bibitem[Dimarco et~al.(2017)Dimarco, Loubère, and Vignal]{dimarco_study_2017}
G.~Dimarco, R.~Loubère, and M.-H. Vignal.
\newblock Study of a {New} {Asymptotic} {Preserving} {Scheme} for the {Euler}
  {System} in the {Low} {Mach} {Number} {Limit}.
\newblock \emph{SIAM Journal on Scientific Computing}, 39\penalty0
  (5):\penalty0 A2099--A2128, Jan. 2017.
\newblock ISSN 1064-8275, 1095-7197.
\newblock \doi{10.1137/16M1069274}.

\bibitem[Ern and Guermond(2022)]{ERN_GUERMOND_I}
A.~Ern and J.-L. Guermond.
\newblock Invariant-domain-preserving high-order time stepping: {I}. explicit
  {Runge}--{Kutta} schemes.
\newblock \emph{SIAM Journal on Scientific Computing}, 44\penalty0
  (5):\penalty0 A3366--A3392, 2022.
\newblock \doi{10.1137/21M145793X}.

\bibitem[Ern and Guermond(2023)]{ERN_GUERMOND_II}
A.~Ern and J.-L. Guermond.
\newblock Invariant-domain preserving high-order time stepping: {II}. {IMEX}
  schemes.
\newblock \emph{SIAM Journal on Scientific Computing}, 45\penalty0
  (5):\penalty0 A2511--A2538, 2023.
\newblock \doi{10.1137/22M1505025}.

\bibitem[Fehn et~al.(2017)Fehn, Wall, and Kronbichler]{FEHN2017392}
N.~Fehn, W.~A. Wall, and M.~Kronbichler.
\newblock On the stability of projection methods for the incompressible
  {Navier}–{Stokes} equations based on high-order discontinuous {Galerkin}
  discretizations.
\newblock \emph{Journal of Computational Physics}, 351:\penalty0 392--421,
  2017.
\newblock ISSN 0021-9991.
\newblock \doi{10.1016/j.jcp.2017.09.031}.

\bibitem[Goudon et~al.(2020)Goudon, Llobell, and
  Minjeaud]{goudon_asymptotic_2020}
T.~Goudon, J.~Llobell, and S.~Minjeaud.
\newblock An asymptotic preserving scheme on staggered grids for the barotropic
  {Euler} system in low {Mach} regimes.
\newblock \emph{Numerical Methods for Partial Differential Equations},
  36\penalty0 (5):\penalty0 1098--1128, 2020.
\newblock ISSN 1098-2426.
\newblock \doi{10.1002/num.22466}.

\bibitem[Gresho and Chan(1990)]{gresho_theory_1990}
P.~M. Gresho and S.~T. Chan.
\newblock On the theory of semi-implicit projection methods for viscous
  incompressible flow and its implementation via a finite element method that
  also introduces a nearly consistent mass matrix. {P}art 2: Implementation.
\newblock \emph{International Journal for Numerical Methods in Fluids},
  11\penalty0 (5):\penalty0 621--659, 1990.
\newblock \doi{10.1002/fld.1650110510}.

\bibitem[Guermond(1996)]{Guermond_Darcy_1996}
J.-L. Guermond.
\newblock Some implementations of projection methods for {Navier}--{Stokes}
  equations.
\newblock \emph{ESAIM: Mod\'elisation math\'ematique et analyse num\'erique},
  30\penalty0 (5):\penalty0 637--667, 1996.
\newblock \doi{10.1051/m2an/1996300506371}.

\bibitem[Guermond and Pasquetti(2013)]{guermond_correction_2013}
J.-L. Guermond and R.~Pasquetti.
\newblock A correction technique for the dispersive effects of mass lumping for
  transport problems.
\newblock \emph{Computer Methods in Applied Mechanics and Engineering},
  253:\penalty0 186--198, Jan. 2013.
\newblock ISSN 00457825.
\newblock \doi{10.1016/j.cma.2012.08.011}.

\bibitem[Guermond and Quartapelle(1998)]{Guermond_Projection_Approx}
J.~L. Guermond and L.~Quartapelle.
\newblock On the approximation of the unsteady {Navier}--{Stokes} equations by
  finite element projection methods.
\newblock \emph{Numerische Mathematik}, 80\penalty0 (2):\penalty0 207--238,
  1998.
\newblock \doi{10.1007/s002110050366}.

\bibitem[Guermond and Quartapelle(2000)]{GUERMOND_INCOMPRESSIBLE}
J.-L. Guermond and L.~Quartapelle.
\newblock A projection {FEM} for variable density incompressible flows.
\newblock \emph{Journal of Computational Physics}, 165\penalty0 (1):\penalty0
  167--188, 2000.
\newblock ISSN 0021-9991.
\newblock \doi{10.1006/jcph.2000.6609}.

\bibitem[Guermond and Salgado(2011)]{Guermond_Projection_Error}
J.-L. Guermond and A.~J. Salgado.
\newblock Error analysis of a fractional time-stepping technique for
  incompressible flows with variable density.
\newblock \emph{SIAM Journal on Numerical Analysis}, 49\penalty0 (3):\penalty0
  917--944, 2011.
\newblock \doi{10.1137/090768758}.

\bibitem[Guermond et~al.(2018)Guermond, Nazarov, Popov, and
  Tomas]{guermond_second_order_euler}
J.-L. Guermond, M.~Nazarov, B.~Popov, and I.~Tomas.
\newblock Second-{Order} {Invariant} {Domain} {Preserving} {Approximation} of
  the {Euler} {Equations} {Using} {Convex} {Limiting}.
\newblock \emph{SIAM Journal on Scientific Computing}, 40\penalty0
  (5):\penalty0 A3211--A3239, 2018.
\newblock \doi{10.1137/17M1149961}.

\bibitem[Guermond et~al.(2019)Guermond, Popov, and
  Tomas]{guermond_invariant_2019}
J.-L. Guermond, B.~Popov, and I.~Tomas.
\newblock Invariant domain preserving discretization-independent schemes and
  convex limiting for hyperbolic systems.
\newblock \emph{Computer Methods in Applied Mechanics and Engineering},
  347:\penalty0 143--175, 2019.
\newblock \doi{10.1016/j.cma.2018.11.036}.

\bibitem[Guermond et~al.(2022)Guermond, Kronbichler, Maier, Popov, and
  Tomas]{Guermond2022}
J.-L. Guermond, M.~Kronbichler, M.~Maier, B.~Popov, and I.~Tomas.
\newblock {On the implementation of a robust and efficient finite element-based
  parallel solver for the compressible Navier-Stokes equations}.
\newblock \emph{Computer Methods in Applied Mechanics and Engineering},
  389:\penalty0 114250, 2022.
\newblock \doi{10.1016/j.cma.2021.114250}.

\bibitem[Guillard and Murrone(2004)]{GUILLARD2004655}
H.~Guillard and A.~Murrone.
\newblock On the behavior of upwind schemes in the low {Mach} number limit:
  {II}. {Godunov} type schemes.
\newblock \emph{Computers \& Fluids}, 33\penalty0 (4):\penalty0 655--675, 2004.
\newblock ISSN 0045-7930.
\newblock \doi{10.1016/j.compfluid.2003.07.001}.

\bibitem[Guillard and Viozat(1999)]{guillard_behaviour_1999}
H.~Guillard and C.~Viozat.
\newblock On the behaviour of upwind schemes in the low {Mach} number limit.
\newblock \emph{Computers \& Fluids}, 28\penalty0 (1):\penalty0 63--86, Jan.
  1999.
\newblock ISSN 0045-7930.
\newblock \doi{10.1016/S0045-7930(98)00017-6}.

\bibitem[Haack et~al.(2012)Haack, Jin, and Liu]{haack_all-speed_2012}
J.~Haack, S.~Jin, and J.-G. Liu.
\newblock An {All}-{Speed} {Asymptotic}-{Preserving} {Method} for the
  {Isentropic} {Euler} and {Navier}-{Stokes} {Equations}.
\newblock \emph{Communications in Computational Physics}, 12\penalty0
  (4):\penalty0 955--980, 2012.
\newblock ISSN 1991-7120, 1815-2406.
\newblock \doi{10.4208/cicp.250910.131011a}.

\bibitem[Herbin et~al.(2021)Herbin, Latché, and Saleh]{herbin_low_2018}
R.~Herbin, J.-C. Latché, and K.~Saleh.
\newblock Low {Mach} number limit of some staggered schemes for compressible
  barotropic flows.
\newblock \emph{Mathematics of Computation}, 90\penalty0 (329):\penalty0
  1039--1087, 2021.
\newblock \doi{10.1090/mcom/3604}.

\bibitem[Hillebrandt and Niemeyer(2000)]{Hillebrandt_2000}
W.~Hillebrandt and J.~C. Niemeyer.
\newblock Type {Ia} supernova explosion models.
\newblock \emph{Annual Review of Astronomy and Astrophysics}, 38\penalty0
  (1):\penalty0 191--230, Sept. 2000.
\newblock ISSN 1545-4282.
\newblock \doi{10.1146/annurev.astro.38.1.191}.

\bibitem[Hope-Collins and di~Mare(2023)]{hope_collins_artificial_2023}
J.~Hope-Collins and L.~di~Mare.
\newblock Artificial diffusion for convective and acoustic low {M}ach number
  flows {I}: Analysis of the modified equations, and application to {R}oe-type
  schemes.
\newblock \emph{Journal of Computational Physics}, 475:\penalty0 111858, 2023.
\newblock \doi{10.1016/j.jcp.2022.111858}.

\bibitem[Jameson et~al.(1981)Jameson, Schmidt, and
  Turkel]{jameson_schmidt_turkel_1981}
A.~Jameson, W.~Schmidt, and E.~Turkel.
\newblock Numerical solution of the {E}uler equations by finite volume methods
  using {R}unge--{K}utta time-stepping schemes.
\newblock In \emph{14th Fluid and Plasma Dynamics Conference}, Palo Alto, CA,
  1981.
\newblock \doi{10.2514/6.1981-1259}.
\newblock AIAA Paper 81-1259.

\bibitem[Karniadakis et~al.(1991)Karniadakis, Israeli, and
  Orszag]{KARNIADAKIS1991414}
G.~E. Karniadakis, M.~Israeli, and S.~A. Orszag.
\newblock High-order splitting methods for the incompressible {Navier}-{Stokes}
  equations.
\newblock \emph{Journal of Computational Physics}, 97\penalty0 (2):\penalty0
  414--443, 1991.
\newblock ISSN 0021-9991.
\newblock \doi{10.1016/0021-9991(91)90007-8}.

\bibitem[Klainerman and Majda(1981)]{Klainerman_Majda_singular_limits}
S.~Klainerman and A.~Majda.
\newblock Singular limits of quasilinear hyperbolic systems with large
  parameters and the incompressible limit of compressible fluids.
\newblock \emph{Communications on Pure and Applied Mathematics}, 34\penalty0
  (4):\penalty0 481--524, 1981.
\newblock \doi{10.1002/cpa.3160340405}.

\bibitem[Klainerman and Majda(1982)]{Klainerman_Majda_compressible_fluids}
S.~Klainerman and A.~Majda.
\newblock Compressible and incompressible fluids.
\newblock \emph{Communications on Pure and Applied Mathematics}, 35\penalty0
  (5):\penalty0 629--651, 1982.
\newblock \doi{10.1002/cpa.3160350503}.

\bibitem[Klein(1995)]{klein_semi-implicit_1995}
R.~Klein.
\newblock Semi-implicit extension of a {Godunov}-type scheme based on low
  {Mach} number asymptotics {I}: one-dimensional flow.
\newblock \emph{Journal of Computational Physics}, 121\penalty0 (2):\penalty0
  213--237, 1995.
\newblock \doi{10.1016/S0021-9991(95)90034-9}.

\bibitem[Klein(2009)]{klein_sound-proof_2009}
R.~Klein.
\newblock Asymptotics, structure, and integration of sound-proof atmospheric
  flow equations.
\newblock \emph{Theoretical and Computational Fluid Dynamics}, 23\penalty0
  (3):\penalty0 161--195, 2009.
\newblock \doi{10.1007/s00162-009-0104-y}.

\bibitem[Kronbichler et~al.(2025)Kronbichler, Maier, and
  Tomas]{kronbichler2025}
M.~Kronbichler, M.~Maier, and I.~Tomas.
\newblock Graph-based methods for hyperbolic systems of conservation laws using
  discontinuous space discretizations.
\newblock \emph{Communications in Computational Physics}, 38\penalty0
  (1):\penalty0 74--108, 2025.
\newblock \doi{10.4208/cicp.OA-2024-0225}.

\bibitem[Maier and Kronbichler(2021)]{Maier2021}
M.~Maier and M.~Kronbichler.
\newblock {Efficient parallel 3D computation of the compressible Euler
  equations with an invariant-domain preserving second-order finite-element
  scheme}.
\newblock \emph{ACM Transactions on Parallel Computing}, 8\penalty0
  (3):\penalty0 16:1--30, 2021.
\newblock \doi{10.1145/3470637}.

\bibitem[Meister(1999)]{meister_asymptotic_1999}
A.~Meister.
\newblock Asymptotic single and multiple scale expansions in the low {Mach}
  number limit.
\newblock \emph{SIAM Journal on Applied Mathematics}, 60\penalty0 (1):\penalty0
  256--271, 1999.
\newblock \doi{10.1137/S0036139998343198}.

\bibitem[{M{\'e}tivier} and
  {Schochet}(2001)]{Metivier_Schochet_incompressible_limit}
G.~{M{\'e}tivier} and S.~{Schochet}.
\newblock {The Incompressible Limit of the Non-Isentropic Euler Equations}.
\newblock \emph{Archive for Rational Mechanics and Analysis}, 158\penalty0
  (1):\penalty0 61--90, May 2001.
\newblock \doi{10.1007/PL00004241}.

\bibitem[Miczek et~al.(2015)Miczek, Röpke, and Edelmann]{Miczek2015}
F.~Miczek, F.~K. Röpke, and P.~V.~F. Edelmann.
\newblock New numerical solver for flows at various {Mach} numbers.
\newblock \emph{Astronomy \& Astrophysics}, 576:\penalty0 A50, 2015.
\newblock \doi{10.1051/0004-6361/201425059}.

\bibitem[M\"uller(1998)]{mueller_low-mach-number_1998}
B.~M\"uller.
\newblock Low-{Mach}-number asymptotics of the {Navier}-{Stokes} equations.
\newblock \emph{Journal of Engineering Mathematics}, 34\penalty0
  (1--2):\penalty0 97--109, 1998.
\newblock \doi{10.1023/A:1004349817404}.

\bibitem[Ogura and Phillips(1962)]{ogura_phillips_1962}
Y.~Ogura and N.~A. Phillips.
\newblock Scale analysis of deep and shallow convection in the atmosphere.
\newblock \emph{Journal of the Atmospheric Sciences}, 19\penalty0 (2):\penalty0
  173--179, 1962.
\newblock \doi{10.1175/1520-0469(1962)019<0173:SAODAS>2.0.CO;2}.

\bibitem[{Schochet}(1986)]{Schochet_incompressible_limit}
S.~{Schochet}.
\newblock {The compressible Euler equations in a bounded domain: Existence of
  solutions and the incompressible limit}.
\newblock \emph{Communications in Mathematical Physics}, 104\penalty0
  (1):\penalty0 49--75, Mar. 1986.
\newblock \doi{10.1007/BF01210792}.

\bibitem[Schochet(2005)]{Schochet_theory_of_low_mach_flows}
S.~Schochet.
\newblock The mathematical theory of low {Mach} number flows.
\newblock \emph{ESAIM : Mod\'elisation math\'ematique et analyse num\'erique},
  39\penalty0 (3):\penalty0 441--458, 2005.
\newblock \doi{10.1051/m2an:2005017}.

\bibitem[Temam(1968)]{Temam1968}
R.~Temam.
\newblock Une méthode d'approximation de la solution des équations de
  {Navier}-{Stokes}.
\newblock \emph{Bulletin de la Société Mathématique de France}, 96:\penalty0
  115--152, 1968.
\newblock \doi{10.24033/bsmf.1662}.

\bibitem[Ukai(1986)]{Ukai_incompressible_limit}
S.~Ukai.
\newblock The incompressible limit and the initial layer of the compressible
  {Euler} equation.
\newblock \emph{Journal of Mathematics of Kyoto University}, 26\penalty0
  (2):\penalty0 323--331, 1986.
\newblock \doi{10.1215/kjm/1250520925}.

\bibitem[Wunsch and Woosley(2004)]{Wunsch_2004}
S.~Wunsch and S.~E. Woosley.
\newblock Convection and off-center ignition in type {Ia} supernovae.
\newblock \emph{The Astrophysical Journal}, 616\penalty0 (2):\penalty0
  1102--1108, dec 2004.
\newblock \doi{10.1086/425116}.

\bibitem[Yee et~al.(1999)Yee, Sandham, and Djomehri]{yee_low_dissipative_1999}
H.~C. Yee, N.~D. Sandham, and M.~J. Djomehri.
\newblock Low-dissipative high-order shock-capturing methods using
  characteristic-based filters.
\newblock \emph{Journal of Computational Physics}, 150\penalty0 (1):\penalty0
  199--238, 1999.
\newblock \doi{10.1006/jcph.1998.6177}.

\end{thebibliography}

\end{document}